\documentclass[reqno, 
a4paper
]{amsart}
\usepackage[utf8]{inputenc}
\usepackage[margin=1.2in]{geometry}
\usepackage[
doi=false,
backend=biber,
style=alphabetic,
]{biblatex}
\usepackage{mathtools}
\usepackage[dvipsnames]{xcolor}
\usepackage{amssymb, amsthm, mdframed, amsmath, pifont} 
\usepackage{multicol}
\usepackage{amsfonts}
\usepackage{enumerate}
\usepackage{pdfpages}
\usepackage{graphicx}
\usepackage{psfrag}
\usepackage{verbatim}
\usepackage{pstricks}
\usepackage{thm-restate}
\usepackage{mathrsfs}
\usepackage[all,knot]{xy}
\usepackage{tikz}
\usepackage{tikz-cd}
\usepackage{caption}
\usepackage[lofdepth,lotdepth]{subfig}
\usepackage{thm-restate}

\usepackage{thmtools}
\usepackage{thm-restate}

\usepackage[colorlinks=true, citecolor=teal,linkcolor=violet]{hyperref}
\usepackage{wrapfig}
\usepackage[linguistics]{forest}

\usepackage{cleveref}
\usepackage{todonotes}

\usepackage{algorithm}
\usepackage{algpseudocode}

\usepackage{aliascnt}

\usepackage[inline]{enumitem}

\usepackage{thmtools}
\usepackage{thm-restate}

\declaretheorem[name=Theorem,numberwithin=section]{thm}
\declaretheorem[name=Technique,sibling=thm]{tech}
\declaretheorem[name=Corollary,sibling=thm]{cor}

\algtext*{EndWhile}
\algtext*{EndIf}

\newtheorem{prop}[thm]{Proposition}
\newtheorem{lemma}[thm]{Lemma}

\theoremstyle{definition}

\newcommand{\lk}{\mathrm{lk}}   
\newcommand{\br}{\mathrm{br}} 
\newcommand{\ZZ}{\mathbb{Z}}
\newcommand{\RR}{\mathbb{R}}
\newcommand{\B}{\mathcal{B}}
\newcommand{\comp}[1]{\overline{#1}}

\newtheorem{question}[thm]{Question}
\newtheorem{example}[thm]{Example}
\newtheorem{re}[thm]{Running Example}
\newtheorem{definition}[thm]{Definition}

\newtheorem*{intdef}{Definition}
\newtheorem*{claim*}{Claim}
\newtheorem{remark}[thm]{Remark}

\newtheorem{claim}[thm]{Claim}
\newtheorem{obs}[thm]{Observation}

\newtheorem{numalg}[thm]{Algorithm}
\newtheorem*{alg*}{Algorithm}

\def\l{{{\ell}}}

\def\epsilon{\varepsilon}

\def\R{\mathbb{R}}
\def\Z{\mathbb{Z}}

\newcommand{\h}{h}
\newcommand{\cS}{\comp{S}}
\newcommand{\qd}{q_{\delta}}
\newcommand{\map}{\beta}
\usepackage{bm}
\newcommand{\bvec}[1]{\vec{\bm{#1}}}
\newcommand{\hg}{h_{\gamma}}
\newcommand{\orb}{\mathcal{O}}
\newcommand{\OS}{\orb_S}
\newcommand{\cOS}{\comp{\orb_S}}

\newcommand{\ovr}[1]{\overrightarrow{#1}}
\newcommand{\ovlr}[1]{\overleftrightarrow{#1}}

\newcommand{\aut}{\mathrm{Aut}}

\begin{document}
\title{Using Linking number to detect Order-Preserving Braids}
\author{Jonathan Johnson, Nancy Scherich, and Hannah Turner} 

\address{Sam Houston State University}
\email{jcj055@shsu.edu}

\address{Elon University}
\email{nscherich@elon.edu}

\address{Stockton University}
\email{hannah.turner@stockton.edu}


\begin{abstract}
 A braid $\beta$ is called order-preserving if and only if the link obtained as the union of the closure of $\beta$ and its axis has bi-orderable link group. In this paper, we extend the work of Cai-Clay-Rolfsen to give a simple diagrammatic and combinatorial method for identifying order-preserving braids using the linking numbers between subbraids.
This generates new examples of order-preserving braids. Excluding full-cycle and reducible braids, our methods can be used to prove that all known examples of order-preserving braids currently in the literature are order-preserving.
\end{abstract}

\maketitle

\section{Introduction}

A group $G$ is called \emph{bi-orderable} if there is a strict total order  on $G$ that is invariant under both left and right multiplication.
Free groups are bi-orderable, and in fact have uncountably many distinct bi-orders \cite{Mag35}.
If an automorphism of the free group preserves \emph{at least one} bi-order on the free group then the automorphism is said to be \emph{order-preserving}.

\begin{question} \label{ques:OP}
Which automorphisms of the free group are order-preserving?

\end{question}

\begin{figure}
    \centering
    \includegraphics[width=0.3\linewidth]{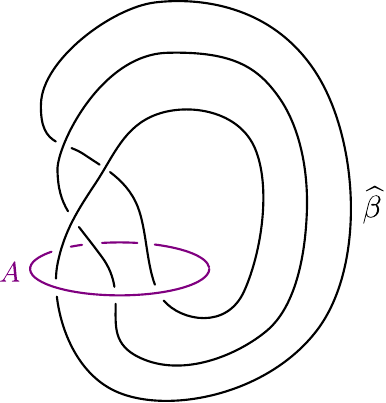}
    \caption{The braided link of $\beta=\sigma_1\sigma_2\sigma_1$ is the link $L=\widehat{\beta}\cup A$ where $A$ is the braid axis.}
    \label{fig:braidedlink}
\end{figure}

The braid group $B_n$ on $n$ strands is the mapping class group of an $n$-punctured disk $D_n$. Hence, $B_n$ can be seen as a subgroup of the automorphism group of $F_n$ via the induced action of $B_n$ on $\pi_1(D_n)\cong F_n$. Among automorphisms of $F_n$, we are particularly interested in which braids are order-preserving. Kin and Rolfsen  pioneered the study of order-preserving braids, noting that a braid $\beta$ is order-preserving if and only if the braided link of $\beta$ (see Figure \ref{fig:braidedlink}) has bi-orderable link group \cite{KR-BraidsOrderings}. Thus, the braid group connects Question \ref{ques:OP} to the study of bi-orderable 3-manifold groups, which has seen much recent interest
\cite{PerRolf03,BRW05,LRR08,CR12,CGW15,CDN16,Ito17,Yam17,JJ1,JJ2,CCR26,JL26,JST26,JohnSeg26}.

Kin and Rolfsen also showed that pure braids are order-preserving, classified which periodic braids are order-preserving, and provided several examples of braids which are not order-preserving \cite{KR-BraidsOrderings}.
In a previous paper, the authors developed and implemented an algorithm that obstructs a braid being order-preserving \cite{JST26}.
Johnson and Le described a sufficient condition for a braid to be order-preserving using the Burau representation \cite{JL26}. Most recently, Cai, Clay, and Rolfsen  found a sufficient condition to verify many braids are order-preserving using the permutation type of a braid and an algebraic condition \cite{CCR26}.

The main result of our paper extends Cai-Clay-Rolfsen's result to a much larger class of braids, and interprets their algebraic condition into a topological condition involving the linking number between subbraids. Essentially, a (natural) subbraid of a braid $\beta$ is a subset of its strands whose closure is a sublink of the closure of $\beta$; see Definition \ref{def:subbraid}. Let $\lk$ denote the linking number.

\begin{thm}\label{thm:main_thm_with_linking}
   Let $\map$ be a braid with closure $\widehat{\beta}$ and $A$ be the braid axis of the braided link of $\beta$. 
   Suppose $\widehat{\beta}$ is the union of two sublinks $L$ and $J$  with subbraid $\beta_L$ corresponding to $L$. If

\begin{enumerate}[label=\textup{(\arabic*)}]
    \item \label{opb_cond} $\beta_L$ is order-preserving, and
     \item \label{gcd_cond} for each knot component $K$ of $J$, there are sublinks $L_1, L_2,\ldots,  L_k$ of $L$ so that
    \[
        \gcd\left(\lk(L_1, K),\lk(L_2, K),\ldots, \lk(L_k, K),\lk(A, K)\right)=1,
    \]
\end{enumerate}
then $\beta$ is order-preserving.
\end{thm}

\begin{remark}
    For different knot components $K$ of $J$, different sublinks of $L$ can be chosen to achieve the $\gcd$ requirement in condition \ref{gcd_cond}. The sublinks of $L$ do not have to union to all of $L$.
\end{remark}



\begin{figure}[b!]
    \centering
    \includegraphics[width=0.8\linewidth]{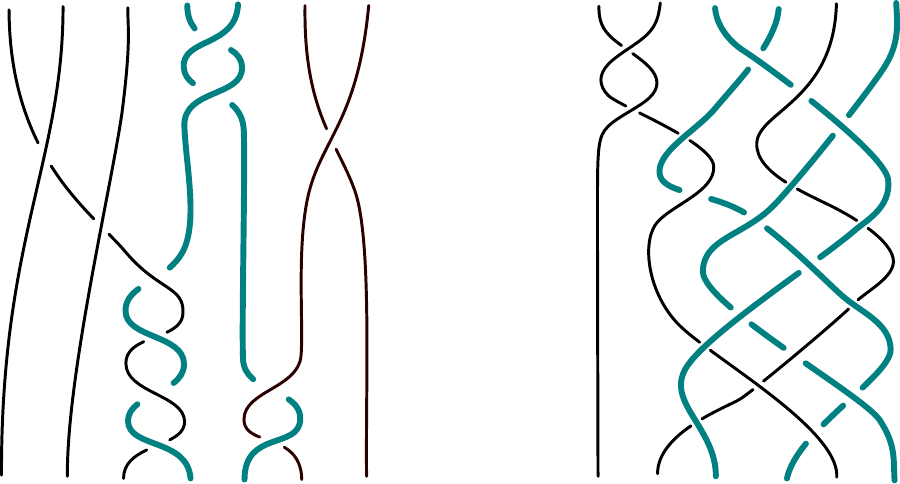}
    \caption{Two braids which can be seen to be order-preserving via Theorem \ref{thm:main_thm_with_linking}. See Examples \ref{ex:thm-general} and \ref{ex:thm-weaving-pure}.}
    \label{fig:thm-egs}
\end{figure}

\begin{definition}[Coprime to a subbraid]
    If braid $\map$ satisfies condition \ref{gcd_cond} of Theorem \ref{thm:main_thm_with_linking} with subbraid $\map_L$, then $\map$ is said to be \emph{coprime to $\beta_L$}. 
\end{definition}

In other words, Theorem \ref{thm:main_thm_with_linking} states that if braid $\map$ is coprime to an order-preserving subbraid then $\map$ is order-preserving.
Note that this theorem holds regardless of any orientation choices.



One of the major selling points for Theorem \ref{thm:main_thm_with_linking} is that condition \ref{gcd_cond} is easily checked combinatorially from a diagram of the braid.
For a demonstration, see Examples \ref{ex:thm-general} and \ref{ex:thm-weaving-pure}.
These examples were not known to be order-preserving before this result.
Theorem \ref{thm:main_thm_with_linking} is the first result in order-preserving braid theory that gives a clear, visual, and easily computable method for affirming that a non-pure braid is order-preserving.

\begin{example}
   \label{ex:thm-general} Consider the braid $\beta$ on the left in Figure \ref{fig:thm-egs}. We chose $\beta_L$ to be the thickened (teal) fourth and fifth strands and note that since $\beta_L$ is pure, it is order-preserving. This confirms condition \ref{opb_cond} of Theorem \ref{thm:main_thm_with_linking}. The remaining thin (black) strands of the braid correspond to $J$. Hence, to satisfy condition \ref{gcd_cond}, we need to compute the linking numbers of the components of $J$ with $L$. Here there are two components of $J$: $K_1$ corresponding to the first three strands, and $K_2$ corresponding to the last two. We compute that $\lk(L,K_1)=-2$ and $\lk(A,K_1)=3$ which gives $\gcd(-2,3)=1$ while $\lk(L,K_2)=1$ and $\lk(A,K_2)=2$ which gives $\gcd(1,2)=1$ as desired. Applying Theorem \ref{thm:main_thm_with_linking} confirms that the braid $\beta$ is itself order-preserving.
\end{example}

Theorem \ref{thm:main_thm_with_linking} can be used as a tool to build new order-preserving braids from known order-preserving braids; start with an order-preserving braid $\beta_L$ and add strands, being careful that closure(s) of the new strands
are coprime to $\map_L$. 

\begin{restatable}{tech}{weavingin}
    \label{tech:weavingin}
     Weaving in any number of pure strands in any positions into an order-preserving braid will result in a order-preserving braid. 
\end{restatable}


The crux of the above technique is that $\gcd$ linking condition is automatically met for pure strands since they link once with the braid axis. In fact, this technique is inspired by the following more general corollary.

\begin{restatable}{cor}{weaving}
\label{cor:weavingin}
 Let $\beta$  be the 
union of two subbraids $\map_1$ and $\map_2$ where $\map_1$ is  order-preserving  and  $\map_2$ is pure. Then, $\beta$ is  coprime to $\map_1$ and is order-preserving.     
\end{restatable}


\begin{example}
\label{ex:thm-weaving-pure}
    Now consider the braid $\beta$ on the right of Figure \ref{fig:thm-egs}. One can think of $\beta$ as constructed using Technique \ref{tech:weavingin} on the thin (black) strands, which we denote $\beta_L$, as follows. The three thick (teal) strands together form a pure braid which is woven into $\beta_L$ arbitrarily. The braid $\beta_L$ was shown to be order-preserving \cite{CCR26}; hence $\beta$ is as well. 
\end{example}


In addition to its ease in application, Theorem \ref{thm:main_thm_with_linking} is incredibly robust.
Excluding full-cycle and reducible braids, Theorem \ref{thm:main_thm_with_linking} can be be used to prove that all known examples of order-preserving braids currently in the literature are order-preserving.
(Full cycle braids have no proper subbraids, so Theorem \ref{thm:main_thm_with_linking} cannot be used to learn new order-preserving information for these kinds of braids.) 
We suspect the robustness of Theorem \ref{thm:main_thm_with_linking} is an indication of how little is known about order-preserving braids, rather than a claim about the universality of the coprime condition. 
A limitation of Theorem \ref{thm:main_thm_with_linking} is that it necessarily depends on starting with an already known  order-preserving braid--it does not have the ability to identify an order-preserving braid uninformed.
This raises the following question.



\begin{question}\label{Qu:iffCCR}
A nonempty subbraid is called  \emph{proper} if it has fewer strands than the original braid.
Is there an order-preserving braid which has proper subbraids but no proper order-preserving subbraids?
\end{question}

To answer this question will require the invention of new techniques that are vastly different from Theorem \ref{thm:main_thm_with_linking}.

 To prove Theorem \ref{thm:main_thm_with_linking}, we first prove a broader algebraic theorem that can be compared more closely to the result of Cai--Clay--Rolfsen  which we generalize \cite[Theorem 3.6]{CCR26}.

\begin{thm}\label{thm:main_thm}
    Let $F_n=\langle x_1,\cdots ,x_n\rangle$, and
    let $\map\in\aut (F_n)$ satisfying 
    \begin{equation*}
        \map(x_i)=y_ix_{\tau(i)}y_i^{-1}
    \end{equation*}
         
    for some permutation $\tau\in S_n$ and conjugating elements $y_i\in F_n$. 
    Choose $S$ to be a nonempty union of orbits of $\tau$, and let $\cS$ be $\{1,2,\cdots,n\}-S$.
    Let $\gamma_1,\ldots ,\gamma_m$ be the orbits of $\tau$ contained in $S$. If 
    the following two conditions are true, then $\map$ is order-preserving.

    \begin{enumerate}[label=\textup{(\arabic*)}]
        \item\label{maincondition_op} The map $f_S\circ \map|_{F_S} $ is an order-preserving automorphism of $F_S$. Here $F_S=\langle x_i \mid i\in S\rangle$ and
         $f_S:F_n\to F_S$ is the forgetful map which sends $x_i\mapsto x_i$ if $i\in S$ and $x_i\mapsto 1$ otherwise. 
         \item\label{maincondition_gcd} For every orbit $\delta$ of $\tau$ contained in $\cS$,  we have  
        \begin{equation*}              \gcd\left(\sum_{i\in\delta}\h_{\gamma_1}(y_i),\ldots,\sum_{i\in\delta}\h_{\gamma_m}(y_i),|
            \delta|\right)=1 
        \end{equation*}
           where for any orbit $\gamma$ of $\tau$, we define $\h_{\gamma}:F_n\to\Z$ by
        \[
            \h_{\gamma}(x_i)=
            \begin{cases}
                1 & i\in\gamma\\
                0 & i\notin\gamma.
            \end{cases}
        \]
        

    \end{enumerate}

\end{thm}

We can recover Cai--Clay--Rolfsen's  result by assuming in Theorem \ref{thm:main_thm} that $\tau$ has a 1-element orbit, and $S$ is taken to be this orbit.

Theorem \ref{thm:main_thm} generalizes the result as well as the proof strategy employed by Cai--Clay--Rolfsen in \cite{CCR26}. To achieve their result, Cai--Clay--Rolfsen define a map $F_n\to\ZZ$ and, given an automorphism $\beta$ of $F_n$, prove that there is a bi-order on the kernel of this map that, under certain conditions, is preserved by $\beta$ and conjugation by elements of $F_n$.
By considering a particular ordered basis of the abelianization of the kernel, the automorphisms induced on the kernel by $\beta$ and conjugation satisfy a condition, which Cai--Clay--Rolfsen calls \emph{positively triangular}.
Similarly, we show an automorphism satisfying the conditions of Theorem \ref{thm:main_thm} is positively triangular, except that we investigate the kernel of the forgetful map $f_S:F_n\to F_S$.
Unlike the map to $\Z$ used by Cai--Clay--Rolfsen, the abelianization of the kernel of $f_S$ has basis indexed by elements of $F_S$ which requires novel techniques to order.




\subsection{Summary and organization of the paper}
The rest of this paper is organized into two broad parts.
The first part focuses on the proof of Theorem \ref{thm:main_thm}, and the second part explores applications of Theorem \ref{thm:main_thm} to braids including the proof of Theorem \ref{thm:main_thm_with_linking}.

In Section \ref{sec:pos_tri}, we state what it means for an automorphism of a module to be positively triangular with respect to an ordered basis and discuss the relationship between positively triangular maps and order-preserving automorphisms.
We also review some important facts about bi-orderable groups and order-preserving maps.


In Section \ref{sec:the_set_up}, we describe the maps an automorphism $\map$ of $F_n$ and conjugation induce on $K_S$, the kernel of the forgetful map $f_S$, and $M_S$, the abelianization of $K_S$.
We then describe a strategy to find an ordered basis $\B$ of $M_S$ for which the maps induced by $\map$ and conjugation are positively triangular by defining a map $q$ from $\B$ to a specially constructed ordered set $X$.
In Section \ref{sec:q_map}, the map $q$ is defined in pieces by partitioning the basis $\B$ and defining maps $q_{\delta}:\B_{\delta}\to X_{\delta}$ where each $X_{\delta}$ is a finite dimensional Euclidean space.
Then we prove Theorem \ref{thm:main_thm}.

In Section \ref{sec:braids background}, we discuss some background information on braids.
We also relate the map $f_S\circ\beta|_{F_S}$ from condition \ref{maincondition_op} in Theorem \ref{thm:main_thm} to subbraids.
In Section \ref{sec:thm_with_linking}, we relate condition \ref{maincondition_gcd} in Theorem \ref{thm:main_thm} to the linking number and prove Theorem \ref{thm:main_thm_with_linking}.
In Section \ref{sec:corolaries}, we discuss some interesting corollaries and examples including Corollary \ref{cor:weavingin}.


\subsection{Acknowledgments.}
The second author was partially supported by the National Science Foundation under Grant No. DMS-2532699. 

\subsection{Dedication.} This paper is dedicated to Dale Rolfsen who passed away during the writing of this article. We are honored to continue his legacy by building upon his foundational work.

\subsection{AI Disclosure.} The authors used ChatGPT to assist in literary searches. Otherwise, no AI was used in the preparation of this article.

\section{Background on Order-Preserving and Positively Triangular maps}\label{sec:pos_tri}

This section hosts generic results about ordered groups, rings, and modules, and when maps preserve these orders. 
We state the results in their most general forms, but we will be interested in applying the results to the free group and the specific modules described the Section \ref{sec:the_set_up}.

\begin{definition}
    \label{def:or-group} A group  with a strict total order $(G,<)$ is \emph{bi-ordered} if for all $f,g,h\in G$ we have $f<g$ implies $hf<hg$ and $fh<gh$. The relation $<$ is called a \emph{bi-order} on $G$, and a group $G$ is called \emph{bi-orderable} if there exists a bi-order of $G$.

\end{definition}

\begin{definition}\label{def:opresere_order}
    Let $S$ be a set with strict total order $<$. A function $f:S\rightarrow S$ \emph{preserves} the order $<$ if for every pair $a,b\in S$ with $a\leq b$, we have $f(a)\leq f(b)$.
\end{definition}

\begin{definition}\label{def:order_preserving}
    Let $G$ be a bi-orderable group. An automorphism $\phi\in\aut(G)$ is \emph{order-preserving} if $\phi$ preserves a bi-order of $G$.
\end{definition}

Notice that two different order-preserving automorphisms of a group may preserve entirely different bi-orders of the group.

A useful technique employed in this paper is to build a bi-order of a group $G$ preserved by a map $\phi\in \aut(G)$ by first bi-ordering a kernel of a map $f:G\rightarrow H$ and pulling back a bi-order of $H$, as explained in the following proposition.
\begin{prop} \label{prop:lexico_op}
    Let $f:G\to H$ be a homomorphism of groups, and let $K=\ker f$.
    Let $\phi\in\aut(G)$ such that $\phi(K)=K$ so $\phi$ induces a well-defined automorphism $\phi_*\in\aut(H)$.
    If there is a bi-order of $K$ preserved by $\phi|_K$ and by conjugation by all elements of $G$ and there is a bi-order of $H$ preserved by $\phi_*$, then $\phi$ preserves a bi-order of $G$.
\end{prop}

\begin{proof}
    Let $<_K$ be a bi-order of $K$ preserved by $\phi|_K$ and preserved by conjugation of all elements of $G$.
    Let $<_H$ be a bi-order of $H$ preserved by $\phi_*$.
    Define an order $<$ on $G$ as follows.
    For all $x,y\in G$, we say $x<y$ if and only if either $f(x)<_H f(y)$ or both $x^{-1}y\in K$ and $1<_Kx^{-1}y$.

    First, we show $<$ is a bi-order of $G$.
    Let $g,x,y\in G$. Suppose that $x<y$.
    Consider the case when $f(x)<_H f(y)$.
    Since $<_H$ is a bi-order,
    \[
        f(gx)=f(g)f(x)<_H f(g)f(y)=f(gy)
    \]
    and
    \[
        f(xg)=f(x)f(g)<_H f(y)f(g)=f(yg)
    \]
    so $gx<gy$ and $xg<yg$.
    
    Consider the case when $x^{-1}y\in K$ and $1<_Kx^{-1}y$.
    Then, $(gx)^{-1}(gy)=x^{-1}y\in K$, and since kernels are normal, $(xg)^{-1}(yg)=g^{-1}x^{-1}yg\in K$.
    Since $1<_Kx^{-1}y$, it follows that $1<_Kx^{-1}g^{-1}gy=(gx)^{-1}(gy)$, and since $<_K$ is preserved by conjugation by elements of $G$, we have that $1<_Kx^{-1}y$ implies that $1<_Kg^{-1}x^{-1}yg=(xg)^{-1}(yg)$.
    Thus, $gx<gy$ and $xg<yg$.

    Now, we show that $<$ is preserved by $\phi$.
    Let $x,y\in G$.
    If $f(x)<_H f(y)$, then since $\phi_*$ preserves $<_H$, we have
    \[
        f(\phi(x))=\phi_*(f(x))<_H \phi_*(f(y))=f(\phi(y))
    \]
    so $\phi(x)<\phi(y)$.
    If $x^{-1}y\in K$ and $1<_Kx^{-1}y$, then since $\phi(K)=K$ and $\phi|_K$ preserves $<_K$, we have that $\phi(x^{-1}y)\in K$ and $1<_K\phi(x^{-1}y)$
    so $\phi(x)<\phi(y)$.
\end{proof}


To prove the algebraically stated Theorem \ref{thm:main_thm}, we need more sophisticated ordered objects than just bi-ordered groups. The remainder of this section introduces these objects and proves several related technical lemmas.

\begin{definition}\label{def:or-ring}
    A pair $(R,<)$ of a commutative ring $R$ with a strict total order $<$ is an \emph{ordered ring} if
    \begin{enumerate}
        \item $(R,<)$ is a bi-ordered group under addition, and       
        \item for all $a>0$ and $b>0$, we have that $ab\geq 0$. \label{or2}
    \end{enumerate}
    When $R$ is an integral domain, the inequality in (\ref{or2}) becomes strict.
\end{definition}

\begin{definition}\label{def:lin-order}
    Let $(R,<_R)$ be an ordered ring, and let $M$ be an $R$-module.
    A total order $<$ of $M$ is a \emph{linear order} if
    \begin{enumerate}
        \item $<$ is a bi-order of $M$ under addition,\label{linord1} and
        \item for all $r>_R0$ and $a,b\in M$, we have that $a<b$ implies $ra<rb$. \label{linord2}
    \end{enumerate}
    Note that any linear order on $M$ gives a bi-order on $M$.
    When $R$ is $\ZZ$, every bi-order of $M$ is a linear order.
\end{definition}

\begin{definition}\label{def:leading_term}
    Let $M$ be a free $R$-module for some ring $R$, and let $(\B,\prec)$ be an ordered basis of $M$.
    Let $x$ be a non trivial element in $M$.
    We can write $x$ as a finite sum $\sum_{i=0}^{n} \lambda_{i}v_{i}$ for some $\{v_i\}_{i=0}^{n}\subseteq \B$ indexed so that $v_{0}\prec v_{1}\prec\cdots\prec v_{n}$ and $\lambda_{0},\ldots, \lambda_{n}\in R$ where $\lambda_0\neq 0$.
    We call $\lambda_0v_{0}$ the \emph{leading term} of $x$ and $\lambda_0$ the \emph{leading coefficient} of $x$.

    Given an automorphism $f\in\aut(M)$, the \emph{leading term map} of $f$ is the function $\alpha:\B\rightarrow \B$ defined so that for all $v\in\B$, the leading term of $f(v)$ is $\lambda\alpha(v)$ for some $\lambda\in R$.
\end{definition}
\begin{definition}\label{def:pt}
    Let $(R,<)$ be an ordered ring and let $M$ be a free $R$-module. Let $\B=\{v_a\}_{a\in A}$ be an ordered basis of $M$ with total order given by $\prec$. An automorphism $f\in \aut(M)$ is \emph{positively triangular with respect to the ordered basis} $\B$ when the following two conditions are satisfied:
    \begin{enumerate}
        \item For all $v_a\in\B$, the leading coefficient of $f(v_a)$ is positive.
        \item The leading term map $\alpha:\B\rightarrow \B$ is injective and preserves the order of $\B$.
    \end{enumerate}
    We simply call an automorphism $f$ \emph{positively triangular} if there exists a basis for which $f$ is positively triangular.
\end{definition}

\begin{definition}
\label{def:lex}
    Let $(R,<_R)$ be an ordered ring and let $M$ be a free $R$-module. Let $\B=\{v_a\}_{a\in A}$ be an ordered basis of $M$ with ordering given by $\prec_{\B}$. 
    The \emph{lexicographical order} $<$ of $M$ induced by the ordering of $R$ and $\B$ is as follows.
    For any two elements $x,y\in M$, there exists some finite subset of $\B$ for which both $x$ and $y$ can be expressed uniquely as linear combinations of these basis vectors. Thus, after perhaps relabeling, there is some $\{v_{i}\}_{i=0}^n\subseteq \B$ we have
    \[x=\sum_{i=0}^{n} x_{i}v_{i} \text{ and }
    y=\sum_{i=0}^{n} y_{i}v_{i}
    \]
    where $v_{i}\prec_{\B} v_{i+1}$ and $x_{i}, y_{i}\in R$.    
    We define $x < y$ in the lexicographical order if $x_{i}<_R y_{i}$ for the first index $i$ where $x_{i}\neq y_{i}$.
    Note that a lexicographic order is a linear order.

    

\end{definition}

\begin{lemma}
\label{lem:pt_on_abelian}
    Let $R$ be an ordered ring. If $M$ is a free $R$-module, and $f\in\aut(M)$ is positively triangular with respect to some ordered basis $\B$ of $M$, then $f$ preserves a linear order of $M$.
    In particular, $f$ preserves a bi-order of $M$.
\end{lemma}
\begin{proof}
    We begin by showing the following claim.
    
    \textit{Claim: For all nontrivial $x\in M$, if $x_0 v_0$ is the leading term of $x$ and $\lambda_0$ is the leading coefficient of $f(v_0)$, then the leading coefficient of $f(x)$ is $x_0\lambda_0$.}

    Let $\prec_{\B}$ denote the order of $\B$.
    Since $x$ is nonzero $x=\sum_{i=0}^{n} x_{i}v_{i}$
    where $v_{i}\prec_{\B} v_{i+1}$ and $x_{i}\in R$ for all $i$ so
    \[
        f(x)=\sum_{i=0}^{n} x_{i}f(v_{i}) .
    \]
    Since $\alpha$, the leading term map of $f$, is injective and preserves $\prec_{\B}$, the leading term of $f(v_0)$ is strictly less than the leading terms of $f(v_1),\ldots,f(v_n)$.
    Thus, the leading term of $f(x)$ is the leading term of $x_{0}f(v_{0})$ which is $x_{0}\lambda_0\alpha(v_{0})$.
    Therefore, the leading coefficient of $f(x)$ is $x_{0}\lambda_0$ proving the claim.
    
    Let $<_R$ denote the order of $R$, and let $<$ denote the lexicographical order on $M$ induced by $\B$.
    Suppose for $x,y\in M$ that $x<y$ so that $0<y-x$.
    Since $y-x$ is nontrivial,
    it has a leading term $r_0v_0$, and
    since $0<y-x$, we have that $0<_Rr_0$.
    By the claim above, the leading coefficient of $f(y-x)$ is $r_0\lambda_0$ where $\lambda_0$ is the leading coefficient of $f(v_0)$, and
    since $f$ is positively triangular, $0<_R\lambda_0$
    so $0<_Rr_0\lambda_0$.
    Thus, we have that the leading coefficient of $f(y-x)$ is positive so in the lexicographic order on $M$, we have that
    \[
        0<f(y-x)=f(y)-f(x)
    \]
    which implies $f(x)<f(y)$.
    Therefore, $f$ preserves the lexicographic order of $M$.
\end{proof}


The following proposition is proved (though not explicitly stated as a fact) in Cai-Clay-Rolfsen.
For the reader's convenience, we have written an argument here.

\begin{prop}[\cite{CCR26}]
\label{prop:ptimpliesop}
    Let $F$ be a free group. Let $\phi\in\aut(F)$, and let $M$ be the abelianization $M:=F/[F,F]$ viewed as a $\Z$-module.
    If the automorphism induced on $M$ by $\phi$ is positively triangular with respect to an ordered basis of $M$, then $\phi$ preserves a bi-order of $F$.
\end{prop}

\begin{proof}
    Suppose $F$ is a free group and $\phi\in\aut(F)$.
    Consider the lower central series of $F$ defined by $F_1=F$ and $F_{k+1}=[F,F_k]$ for $k\in\ZZ^+$.
    For each $k$, since $F_{k+1}$ is characteristic in $F_k$, the automorphism $\phi$ induces a well-defined automorphism $\phi_k$ on each quotient $A_k:=F_k/F_{k+1}$.
    Notice that $M=F/[F,F]=A_1$.

    If each $\phi_k$ preserves a bi-order $<_k$ of the quotient $A_k$, then we can define a bi-order on $F$ by defining an element to be positive precisely when it is positive in some $A_k$.
    In other words, we define $g$ to be positive if and only if for some $k$, we have $g\in F_k-F_{k+1}$ and $[g]>_k 1$ where $[g]$ is the class of $g$ in $A_k$.
    We can then define $a<b$ if and only if $a^{-1}b$ is positive.
    This order is preserved by $\phi$ since each $\phi_k$ preserves $<_k$.

    Let $\B$ be a basis of $M=A_1$, and let $\prec$ be a total order of $\B$.
    Suppose $\phi_1$ is positively triangular with respect to the ordered basis $(\B,\prec)$.
    Let $M_k$ denote $M^{\otimes_{\ZZ}k}$, the $k$-fold tensor product of $M$.
    By \cite[Lemma 4.5]{PerRolf03}, there are embeddings $A_k\hookrightarrow M_k$ for each $k$ such that the following diagram commutes.

    \begin{center}
    \begin{tikzcd}
        A_k \arrow[hook]{r} \arrow{d}{\phi_k} & M_k \arrow{d}{\phi_1^{\otimes k}} \\
        A_k \arrow[hook]{r} & M_k
    \end{tikzcd}
    \end{center}

    Using Lemma \ref{lem:pt_on_abelian}, if $\phi_1^{\otimes k}$ is positively triangular with respect to some basis then $\phi_1^{\otimes k}$ preserves a bi-order of $M_k$.
    By pulling this order back, we get a bi-order of $A_k$ preserved by $\phi_k$.
    Thus, it is sufficient to show that $\phi_1^{\otimes k}$ is positively triangular with respect to some basis of $M_k$ for all $k\in\ZZ^+$.

    Given $k\in\ZZ^+$, the set $\B_k=\{v_1\otimes \cdots\otimes v_k\,|\,v_i\in\B\}$ is a basis of $M_k$.
    Given two elements $v=v_1\otimes \cdots\otimes v_k$ and $v'=v'_1\otimes \cdots\otimes v'_k$ in $\B_k$, define $v\prec_k v'$ if and only if for some $1\leq \ell\leq k$,
    \begin{enumerate}
        \item $v_\ell\prec v'_\ell$ and
        \item $v_j=v'_j$ for $j=1,\ldots,l-1$.
    \end{enumerate}
    Since $\phi_1$ is positively triangular with respect to $\B$, there is a bijection $\alpha:\B\to\B$ such that for each $v\in \B$,
    \begin{enumerate}
        \item $\phi_1(v)=\sum_{j=0}^{m}\lambda_{j}v_{j}$ where $v_{0}\prec v_{1}\prec \cdots \prec v_{m}$,\label{pt1}
        \item $\alpha(v)=v_{0}$, and \label{pt2}
        \item $\lambda_{0}>0$. \label{pt3}
    \end{enumerate}
    Define $\alpha_k:\B_k\to\B_k$ by $\alpha_k(v_1\otimes \cdots\otimes v_k)=\alpha(v_1)\otimes \cdots\otimes \alpha(v_k)$.
    Since $\alpha$ is a bijection, $\alpha_k$ is also.
    Furthermore, $\alpha_k$ preserves the order $\prec_k$ on $\B_k$.

    Let $v_1\otimes \cdots\otimes v_k\in\B_k$. For each $i=1,\ldots,k$, define the positive integer $m_i$, the basis elements $v_{i,0},\ldots,v_{i,m_i}$, and the integers $\lambda_{i,0},\ldots,\lambda_{i,m_i}$ be such that $\phi_1(v_i)$ satisfies (\ref{pt1}), (\ref{pt2}), and (\ref{pt3}) above.
    \begin{align*}
        \phi_1^{\otimes k}(v_1\otimes \cdots\otimes v_k)=&\phi_1(v_1)\otimes \cdots\otimes \phi_1(v_k)\\
        =&\left(\sum_{j=0}^{m_1}\lambda_{1,j}v_{1,j}\right)\otimes\cdots\otimes\left(\sum_{j=0}^{m_k}\lambda_{k,j}v_{k,j}\right)\\
        =&\sum_{j_0=0}^{m_0}\cdots\sum_{j_k=0}^{m_k}\left[(\lambda_{1,j_1}\cdots\lambda_{k,j_k}) v_{1,j_1}\otimes\cdots\otimes v_{k,j_k}\right]\\
        =& (\lambda_{1,0}\cdots\lambda_{k,0}) v_{1,0}\otimes\cdots\otimes v_{k,0}+\text{higher order terms}\\
        =& (\lambda_{1,0}\cdots\lambda_{k,0}) \alpha_k(v_{1}\otimes\cdots\otimes v_{k})+\text{higher order terms}\\
    \end{align*}
    Since each $\lambda_{i,0}>0$, we have that $\lambda_{1,0}\cdots\lambda_{k,0}>0$.
    Thus, $\phi_1^{\otimes k}$ is positively triangular with respect to $(\B_k,\prec_k)$.
    It follows by the discussion above that $\phi$ is order-preserving.
\end{proof}

Identifying when an automorphism is positively triangular seems to rely on finding the perfect basis, of which there are infinitely many possible choices. However this next proposition gives a way to check for positively triangular by looking at \emph{any} basis which $f$ fixes set-wise.

\begin{prop}\label{prop:orderbasisiffpt} Let $f\in Aut(M)$ and $\B$ be a basis of $M$ for which $f(\B)=\B$. Then $f$ is positively triangular if and only if $f$ preserves an ordering of $\B$.
\end{prop}

\begin{proof}
    If $f$ is positively triangular then $f$ preserves a linear order of $M$ by Lemma \ref{lem:pt_on_abelian}.
    We can then restrict the linear order on to $M$ to a total order on $\B$ which by assumption is preserved by $f$. 
    On the other hand, if $f$ preserves a total order of $\B$, then by choosing $\alpha$ to be $f$, we see that $f$ is positively triangular with respect to $\B$ by definition.
\end{proof}

\section{A Recipe to Prove Theorem \ref{thm:main_thm}}\label{sec:the_set_up}

In this section, we establish notation and prove important facts about the action of $\beta$ and conjugation on the kernel of the forgetful map $f_S$ which will be used extensively in  Section \ref{sec:q_map} when we prove Theorem \ref{thm:main_thm}.

\subsection{Notation Conventions for Automorphisms of the Free Group}\label{Sec:notation_conventions} 
   Let $F_n=\langle x_1,\cdots ,x_n\rangle$ be the free group of rank $n$, and
    let $\map\in\aut (F_n)$ satisfying 
    \begin{equation}\label{eq:braid_action}
        \map(x_i)=y_ix_{\tau(i)}y_i^{-1}
    \end{equation}
         
    for some permutation $\tau\in S_n$ and conjugating elements $y_i\in F_n$. 
    The permutation $\tau$ is called the \emph{permutation type} of $\map$. (Later in the paper, we will restrict  $\map$ to be a braid under the mapping class group action as described in Section \ref{sec:braids background} Equation (\ref{eq:dagger}). The permutation $\tau$ will be the image of $\map$ under the mapping $B_n\rightarrow S_n$ that sends $\sigma_i$ to the transposition of $i$ and $i+1$.)

   Since $\tau$ is a bijection, its orbits partition $\{1,2,\cdots, n\}$. 
    Let $S$ be a nonempty union of the orbits of $\tau$, and let $\cS$ be $\{1,2,\cdots,n\}-S$. We allow $\cS$ to be empty. 
     Denote the size of $S$ by $s:=|S|$.
\begin{definition}\label{def:fSandKS}
    Let $F_S=\langle x_i \mid i\in S\rangle$ be the free subgroup of rank $s$ in $F_n$ and $f_S:F_n\to F_S$ be the forgetful map defined by
    \begin{equation}\label{eq:def_of_f_S}
    f_S(x_i)=
    \begin{cases}
    x_i &\text{ if } i\in S \\
     1 &\text{ otherwise. }
    \end{cases} 
    \end{equation}
    Denote $K_S:=\ker(f_S)$.
    The map $\map$ induces an automorphism of $F_S$ by composing with the forgetful map. We denote this induced map by \begin{equation}\label{eq:beta_S}
    \map_S:=f_S\circ \map|_{F_S},
\end{equation}
\end{definition}

We prove $\map_S$ is an element of $\aut(F_S)$ in Proposition \ref{prop:map_S_is_aut}.
For each $u\in F_S$, let $c_u\in\aut(K_S)$ be conjugation by $u$. (This is well-defined since $K_S$ is a kernel and hence is normal in $F_S$.)

\begin{lemma}\label{lem:lex_op}
    If there is a bi-order of $F_S$ preserved by $\map_S$ and a bi-order of $K_S$ preserved by $\map$ and preserved by $c_u$ for every element $u\in F_S$, then $\map$ is order-preserving.
\end{lemma}

\begin{proof}
    Since any element $g$ of $F_n$ can be written as $ux$ where $u\in F_S$ and $x\in K_S$, any bi-order of $K_S$ preserved by $c_u$ is also preserved by conjugation by $g$.
    Thus, the lemma follows from Proposition \ref{prop:lexico_op} by taking $f=f_S$, $G=F_n$, $H=F_S$ and $\phi=\map$.
\end{proof}

As we build toward a proof of Theorem \ref{thm:main_thm}, a hypothesis in the theorem statement is that $\beta_S$ is order-preserving (i.e. preserves an order of $F_S$). We now point out that a consequence of Lemma \ref{lem:lex_op} is that we may now focus on producing an order of $K_S$ preserved by the $\map$ action and conjugation. In the next section, we develop the structure of $K_S$ and its abelianization $M_S$.

 \subsection{Understanding the structure of the kernel of the forgetful map.}   
\begin{figure}
    \centering
    \includegraphics[width=0.9\linewidth]{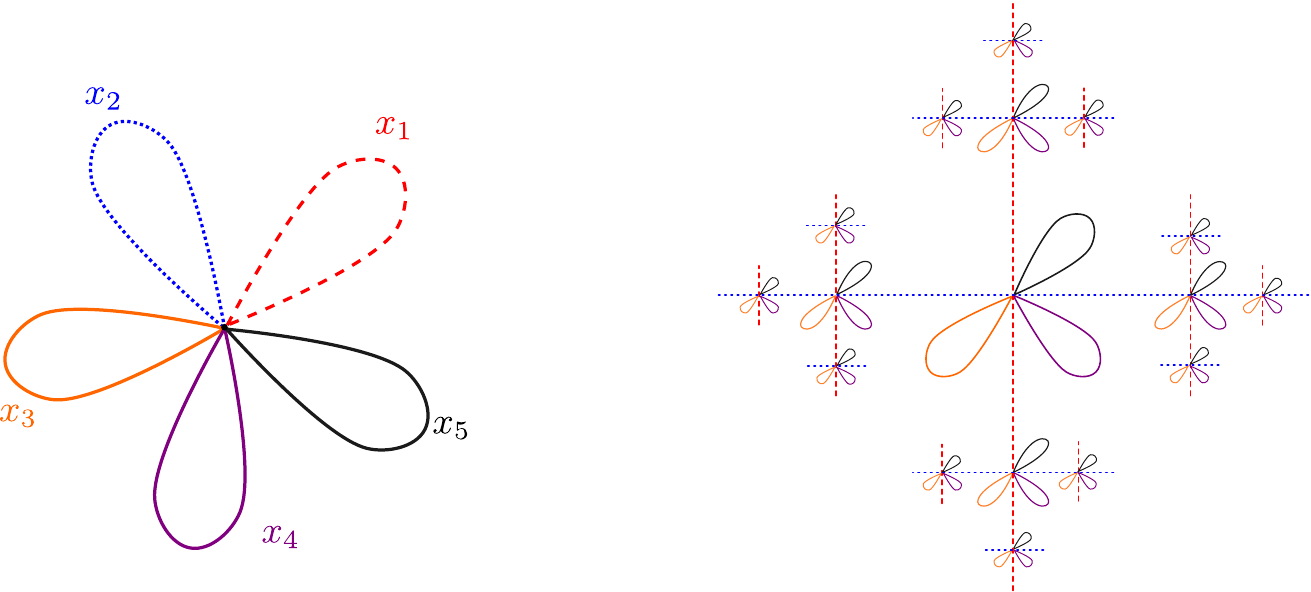}
    \caption{The bouquet of circles $C$ has $\pi_1(C)\cong F_5$. The graph $\Gamma$ on the right is the covering space of $C$ corresponding to $K_S=\ker f_S$ where $S=\{1,2\}.$ In other words $\pi_1(\Gamma)\cong K_S$ and $H_1(\Gamma)\cong M_S$.}
    \label{fig:M_graph}
\end{figure}

Since $K_S$ is a subgroup of the free group $F_n$, it is also a free group \cite{Niel21,Schr27}.
The subgroup $K_S$ is freely generated by the set 
\begin{equation}\{wx_iw^{-1}\,|\,w\in F_S,i\in \comp{S}\}.\end{equation}
For a topological perspective, $K_S$ is the fundamental group of the covering space $\Gamma$ of the bouquet of $n$-circles with deck group $F_S$. The space $\Gamma$ is homotopic to the Cayley Graph of $F_S$ with $|\bar{S}|$ bouquet of circles at every node. See Figure \ref{fig:M_graph} for an example when $n=5$ and $|S|=2$.
Using this generating set, we show that $\map$ fixes $K_S$ as a set.

\begin{lemma}
    $\map(K_S)=K_S$.
\end{lemma}
\begin{proof}
For all $w\in F_S$ and $i\in \comp{S}$, we have that $f_S(x_{\tau(i)})=1$ so
\[
    f_S(\map(wx_iw^{-1}))=f_S(\map(w)y_ix_{\tau(i)}y_i^{-1}\map(w)^{-1})=1 
\]
where $y_i$ is determined by the action of $\map$ on $x_i$ as in Equation (\ref{eq:braid_action}). Notice also that if $i\in \bar{S}$ then $\tau^k(i)\in \bar{S}$ for any $k\in \Z$. Thus,
\[
    f_S(\map^{-1}(wx_iw^{-1}))=f_S(\map^{-1}(wy_{\tau^{-1}(i)}^{-1})x_{\tau^{-1}(i)}\map^{-1}(y_{\tau^{-1}(i)}w^{-1}))=1 
\]
which shows $\map(K_S)=K_S$.
\end{proof}

\begin{prop}\label{prop:map_S_is_aut}
    $\map_S$ is an element of $\aut(F_S).$
\end{prop}

\begin{proof}
    First, we show that $\map_S$ is injective.
    Recall that $K_S=\ker f_S$. Since $\ker (f_S\circ\map)=\beta^{-1}(\ker f_S)=\ker f_S$, we have that
    \[
        \ker (f_S\circ\map|_{F_S})=\ker(f_S\circ\map)\cap F_S=\ker f_S\cap F_S.
    \]
    The forgetful map $f_S$ is the identity map when restricted to $F_S$. Thus, if $x\in \ker f_S\cap F_S$, then $x=1$.
    Since $\ker (f_S\circ\map|_{F_S})=1$, it follows that $\map_S$ is injective.

    \textit{Claim: $f_S\map f_S=f_S \map$.}
    
    This can be seen on the generators of $F_n$.
    For any generator $x_i$ of $F_n$, if $x_i\in F_S$ then $f_S(x_i)=x_i$ and $f_S\map (f_S(x_i))=f_S\map(x_i)$. 
    Otherwise, $x_i\notin F_S$ and $f_S(x_i)=1$ with $\beta(x_i)=y_ix_{\tau(i)}y_i^{-1}$ for $x_{\tau(i)}\notin F_S$.
    In this case, 
    \[
        f_S\map(x_i)=f_S\left( y_ix_{\tau(i)}y_i^{-1}\right)=f_S(y_i)f_S(x_{\tau(i)})f_S(y_i^{-1})
        =f_S(y_i)1f_S(y_i^{-1})=1
    \]
    so
    \[
        f_S\map f_S(x_i)=f_S\map(1)= 1=f_S\map(x_i).
    \]

    Now for surjectivity, let $x_i$ be any generator of the image $F_S$. 
Since $S$ was chosen to be a union of orbits from the action of $\map$, there exists $x_j$ in $F_S$ (as opposed to generically in $F_n$) so that $\map|_{F_S}(x_j)=yx_iy^{-1}$ for some $y\in F_n$.

Consider the element $\alpha=f_S\left( \map^{-1}(y^{-1})\right)x_j f_S \left( \map^{-1}(y)\right)$
which is an element of $F_S$ since $x_j\in F_S$ and the image of $f_S$ is $F_S$. Applying $\map_S$ to $\alpha$ yields $x_i$ as desired:
\begin{align*}
\map_S(\alpha)&=f_S\map|_{F_S}\Big{(}f_S\left( \map^{-1}(y^{-1})\right)x_j f_S \left( \map^{-1}(y)\right) \Big{)}\\
&=f_S\map|_{F_S}f_S\left( \map^{-1}(y^{-1})\right)f_S\Big{(}yx_iy^{-1}\Big{)}f_S\map|_{F_S}f_S\left(\map^{-1}(y) \right)\\
&=f_S\map f_S\left( \map^{-1}(y^{-1})\right)f_S\Big{(}yx_iy^{-1}\Big{)}f_S\map f_S\left(\map^{-1}(y) \right)\\
&=f_S\map\left( \map^{-1}(y^{-1})\right)f_S\Big{(}yx_iy^{-1}\Big{)}f_S\map\left(\map^{-1}(y) \right)\\
&=f_S(y^{-1})f_S(y)x_if_S(y^{-1})f_S(y)=x_i.
\end{align*}
    
\end{proof}



\subsection{The structure of the abelianization.}
Recall that $K_S=\ker(f_S)$, and let $M_S$ be the abelianization of $K_S$, that is $M_S:=K_S/[K_S,K_S]$. 

\begin{definition}\label{def:basisB}

For all $w\in F_S$ and $i\in\cS$, let \[w\theta_i:=[wx_iw^{-1}]\in M_S,\]

where $x_i$ is a generator of $F_n$.
As a $\ZZ$-module, $M_S$ has basis \begin{equation}\label{eq:def_ofB_basis}
\B:=\{w\theta_i\,|\,w\in F_S,i\in \comp{S}\},\end{equation}

which can be verified topologically from the construction defined in Figure \ref{fig:M_graph}.

\end{definition}

Given $g\in K_S$, we denote the class of $g$ in $M_S$ by $[g]$. For $w\in F_S$ and $g\in K_S$ we denote
\begin{equation}\label{eq:conj_bracket_notation}
w[g]:=[wgw^{-1}].\end{equation}

Since $M_S$ is abelian, we denote its operation with $+$.
In general, if $a,b\in K_S$ then  
\[[ab]=[a]+[b]=[b]+[a]\in M_S.\]
However, if either $a$ or $b$ is not in $K_S$ then $[ab]\neq [a]+[b]$ in $M_S$.
For example, if $w\in K_S$, then $w[g]=[w]+[g]+[w^{-1}]=[g]$, but when $g\notin K_S$, then $w[g]$ is not necessarily equal to $[g]$.

Since $\map(K_S)=K_S$, $c_u(K_S)=K_S$ for all $u\in F_S$, and $[K_S,K_S]$ is characteristic in $K_S$, there are well-defined automorphisms of $M_S$ induced by $\map$ and $c_u$ for all $u\in F_S$.
We will abuse notation and refer to these as $\map$ and $c_u$ as well. The next lemma explains how the actions of $\map$ and $c_u$ behave on the basis $\B$.
\begin{lemma} \label{lem:braidconjaction}
    For all $v\in F_S$ and $i\in\cS$,
    \begin{equation}\label{braideqinlem}
         \map(v\theta_i)=\map_S(v)f_S(y_i)\theta_{\tau(i)}
    \end{equation}
    and
    \begin{equation}\label{conjeqinlem}
        c_u(v\theta_i)=uv\theta_i
    \end{equation}
    for all $u\in F_S$.
    In particular, both $\map$ and $c_u$ fix $\B$ set-wise.
\end{lemma}

\begin{proof}

Notice that for all $g\in K_S$ and $z\in F_n$,
\begin{align*}
    [zg z^{-1}]&=[zf_S(z)^{-1}f_S(z)g f_S(z)^{-1}f_S(z)z^{-1}]\\
    &=[zf_S(z)^{-1}]+[f_S(z)g f_S(z)^{-1}]+[f_S(z)z^{-1}]\tag{each term is in $K_S$}\\
    &=[f_S(z)g f_S(z)^{-1}]\tag{$M_S$ is abelian}\\
    &=f_S(z)[g] \tag{by Equation (\ref{eq:conj_bracket_notation})},
\end{align*}
thus \begin{equation}[zg z^{-1}]=f_S(z)[g].\label{eq:pull_f_out}
\end{equation}
    Now let $v\in F_S$ and $i\in\cS$.
    \begin{align*}
        \map(v\theta_i)=&\map([vx_iv^{-1}])\\
        =&[\map(v)y_ix_{\tau(i)}y_i^{-1}\map(v)^{-1}] \tag{by Equation (\ref{eq:braid_action})}\\
        =&f_S(\map(v)y_i)[x_{\tau(i)}]\tag{by Equation (\ref{eq:pull_f_out})}\\
=&\map_S(v)f_S(y_i)\theta_{\tau(i)} \tag{by definition of $\beta_S$}
    \end{align*}
    Finally, let $u\in F_S$.
    \[
        c_u(v\theta_i)=[uvx_iv^{-1}u^{-1}]=uv\theta_i
    \]
\end{proof}



\subsection{A Recipe to Prove Theorem \ref{thm:main_thm}}
 With Proposition \ref{prop:orderbasisiffpt} in mind, checking whether the induced actions of $\beta$ and $c_u$ on $K_S$ are positively triangular with respect to $\B$ amounts to producing a total order on the basis $\B$ that is preserved by $\beta$ and by $c_u$ for all $u\in F_S$.  
 The next lemma describes a method to create such an order using a map $q:\B\rightarrow X$ to an ordered set $X$.

 \begin{lemma}\label{lem:general_recipe}
     Suppose $<_S$ is a bi-order of $F_S$ preserved by $\beta_S$ \textup{(}i.e. $\beta_S$ is order-preserving\textup{)}.
     Let $(X,<_X)$ be an ordered set and suppose we have $q:\B\rightarrow X$ satisfying the following conditions:

        \begin{enumerate}[label=\textup{(L\arabic*)}]
            \item \label{rec1} If $q(w\theta_i)=q(v\theta_j)$, then $i=j$.
            \item \label{rec2} If $q(w\theta_i)=q(v\theta_j)$, then $q(\map(w\theta_i))=q(\map(v\theta_j))$ and $    q(c_u(w\theta_i))=q(c_u(v\theta_j))$. This implies that the maps $q\beta q^{-1}$ and $qc_u q^{-1}$, called the induced maps of $\map$ and $c_u$, are well defined maps on $q(\B)$.
            \item \label{rec3} The maps induced by $\map$ and $c_u$ are injective.
            \item \label{rec4} The maps induced by  $\map$ and $c_u$ preserve the order $<_X$.
        \end{enumerate}
Then, the order $<_\B$ defined by 
$$w\theta_i<_\B v\theta_j \text{ when } q(w\theta_i)<_Xq(v\theta_j), \text{ or, when } q(w\theta_i)=q(v\theta_j) \text{ and } w<_S v$$

is a total order on $\B$ that is preserved by $\beta$ and $c_u$ for all $u\in F_S$.\footnote{The order $<_\B$ should be thought of as pushing the elements from $\B$ to $X$ by $q$ and then using the order $<_X$ in $X$. Any ties coming from the kernel of $q$ are then broken by $<_S$.}
\end{lemma}

\begin{proof} First, we argue that $<_\B$ is a total order of $\B$, and then turn to the actions of $\beta$ and $c_u$.
The idea is that $<_\B$ is built from the orders $<_X$ and $<_S$ where $<_S$ is used to order basis elements whose images under $q$ are the same, and $<_X$ is used to order basis elements whose images are different.
   
\noindent(\textbf{Total order}): Let $w\theta_i$ and $v\theta_j$ be two distinct elements of $\B$. Then we wish to show these elements are comparable in the order $<_\B$. There are two cases: either $q(w\theta_i)$ and $q(v\theta_j)$ are distinct, or not.

The first case is immediate; since when $q(w\theta_i)\neq q(v\theta_j)$ we use the total order $<_X$ to compare the two elements. 

In the second case, we cannot use $<_X$ but must use $<_S$. By \ref{rec1}, we must have $i=j.$ This is implies that $w\neq v$, otherwise $w\theta_i=v\theta_j$ to begin with. Now, either $w<_Sv$ or $v<_S w$. 

(\textbf{Order preserved by $\map$ and $c_u$}):  Next, we show that $<_\B$ is preserved by the actions of $\map$ and $c_u$, for every $u\in F_S$.
Again we have two cases.

\underline{Case 1: ($q(w\theta_i)\neq q(v\theta_j)$)}. Assume that  $w\theta_i<_B v\theta_j$. By definition of $<_\B$, we must have that $q(w\theta_i)<_X q(v\theta_j)$. By \ref{rec4} the maps induced by  $\beta$ and $c_u$ preserve the order $<_X$. Applying the induced maps to both sides of the inequality $q(w\theta_i)<_X q(v\theta_j)$ yields $q(\map(w\theta_i))<_X q(\map(v\theta_j))$ and $q(c_u(w\theta_i))<_X q(c_u(v\theta_j))$ respectively -- note that we cannot have equality in either equation by \ref{rec3}. Using the order $<_X$, we conclude that $\map(w\theta_i)<_\B \map(v\theta_j)$ and $c_u(w\theta_i)<_\B c_u(v\theta_j)$ as desired.

\underline{Case 2: ($q(w\theta_i)=q(v\theta_j)$)}. We first consider the action of $\beta$. Suppose $w\theta_i<_\B v\theta_j$.   Again, we note that $i=j$ \ref{rec1}, and that $w<_S v$ by the definition of $<_\B$. We wish to show that $\map(w\theta_i)<_\B \map(v\theta_i)$.

By \ref{rec2}, we can conclude that $q(\map(w\theta_i))=q(\map(v\theta_i))$ and hence to compare these two elements we must use $<_S$. By Equation (\ref{braideqinlem}) we have that $\map(w\theta_i)=\map_S(w)f_S(y_i)\theta_{\tau(i)}$ and we have that $\map(v\theta_i)=\map_S(v)f_S(y_i)\theta_{\tau(i)}$. Hence, we must check that $\map_S(w)f_S(y_i)<_S\map_S(v)f_S(y_i)$. This follows from the fact that $<_S$ is right-invariant and preserved by $\map_S$ by assumption.

For the action of $c_u$, again we have that $q(w\theta_i)=q(v\theta_j)$, and so $i=j$. We assume that $w\theta_i<_\B v\theta_i$ so that again  $w<_S v$. We must show that $c_u(w\theta_i)<_\B c_u(v\theta_i)$. 

By \ref{rec2} we have that $q(c_u(w\theta_i))=q(c_u(v\theta_i))$, and again we must use $<_S$ to compare the two elements. By Equation (\ref{conjeqinlem}), we have that $c_u(w\theta_i)=uw\theta_i$ and that $c_u(v\theta_i)=uv\theta_i$. Hence, from left invariance, we conclude $uw<_S uv$.
\end{proof}

 We build a map $q$ in small pieces by partitioning $\B$ and defining maps on the partitions.

\subsubsection{Partitioning the basis $\B$}

Recall from Definition  \ref{def:basisB} that $\B=\{w\theta_i\,|\,w\in F_S,i\in \comp{S}\}$ is a basis of $M_S$.
Consider $w\theta_i\in\B$, and let $\delta$ be the unique orbit of $\tau$ such that $i\in\delta$.
By Lemma \ref{lem:braidconjaction}, both $\map$ and $c_u$ map the basis element $w\theta_i$ to elements of the form $w'\theta_{i'}$ where $i'\in\delta$.
In light of this, we further decompose $\B$ into partitions based on the orbits of $\tau$ contained in $\comp{S}$. 
\begin{definition}\label{defn:orbits}
    Let $\orb$ be the set of orbits of $\tau$.
    Define $\OS$ and $\cOS$ as follows.
    \[
        \OS=\{\gamma\in\orb\,|\gamma\subset S\}\hspace{1.5cm}
        \cOS=\{\gamma\in\orb\,|\gamma\subset\cS\}
    \]
\end{definition}
\begin{definition}\label{def:Bdelta}
    For each orbit $\delta\in\cOS$, let
    \begin{equation}
        \B_{\delta}:=\{w\theta_i\,|w\in F_S,i\in\delta\}.
    \end{equation}
\end{definition}
By Lemma \ref{lem:braidconjaction}, we can see that in fact  both $\map$ and $c_u$ fix $\B_{\delta}$ set-wise for every $\delta$. 
With Lemma \ref{lem:general_recipe} in mind, we aim to find an ordered set $X$ and set map $q: \B\rightarrow X$ which satisfies conditions \ref{rec1}-\ref{rec4}. 
Using this $\delta$-decomposition of $\B$, for each $\delta$, if we find a set $X_{\delta}$ and a map $q_{\delta}:\B_{\delta}\to X_{\delta}$ satisfying \ref{rec1}-
\ref{rec4}, then we can patch together the $X_\delta$ sets along with their $q_\delta$ maps to form the desired $X$ and $q$ map satisfying the hypothesis of Lemma \ref{lem:braidconjaction}.
\begin{lemma}\label{lem:decomposition}
    Suppose $<_S$ is a bi-order of $F_S$ preserved by $\beta_S$ \textup{(}i.e. $\beta_S$ is order-preserving\textup{)}.
    Further assume that for each $\delta\in\cOS$ there is an ordered set $X_{\delta}$ and a map $q_{\delta}:\B_{\delta}\to X_{\delta}$ satisfying \textup{\ref{rec1}}-
    \textup{\ref{rec4}} from Lemma \textup{\ref{lem:general_recipe}}.
    Let 
    \[
        X=\bigsqcup_{\delta \in \cOS}X_{\delta},
    \]
    and let $q:\B\to X$ be the map defined by $q(x)=q_{\delta}(x)$ whenever $x\in \B_{\delta}$. 
    
    Then, $X$ can be ordered so that $X$ and $q: \B \to X$ satisfy \textup{\ref{rec1}}-
    \textup{\ref{rec4}}. 
     Moreover, there is a total ordering on $\B$ that is preserved by $\map_S$ and $c_u$ for all $u\in F_S$.
\end{lemma}

\begin{proof}
    For each $\delta \in\cOS$, denote the order on $X_\delta$  by $<_{\delta}$. 
    Choose any total order on $\cOS$ and denote this order by $<_{\cOS}$. Let $x$ and $y$ be elements of $X$. Then $x\in X_\delta$ and $y\in X_{\delta'}$ for some $\delta, \delta'\in \cOS$. Then we define $x<y$ if and only if either (1) $\delta<_{\cOS} \delta'$ or (2) $\delta=\delta'$ and $x<_\delta y.$ This gives a strict total order on $X$.

    Further, it is not difficult to check that since $\qd$ satisfies \ref{rec1}-\ref{rec4}, $q$ also satisfies \ref{rec1}-\ref{rec4}. Now applying Lemma \ref{lem:general_recipe}, we obtain a total ordering on $\B$ that is preserved by $\map_S$ and $c_u$ for all $u\in F_S$.

\end{proof}

Putting all the pieces together, here is a recipe to prove Theorem \ref{thm:main_thm}:
\begin{enumerate}
    \item Start with $\map\in \aut(F_n)$ and an ordering of $F_S$ preserved by $\beta_S$. If one can find a maps $q_\delta$ and an ordered set $X_\delta$ satisfying \ref{rec1}-\ref{rec4}, then by Lemma \ref{lem:decomposition}, $\map_S$ and $c_u$ preserve a total order of $\B$, for all $u\in F_S$.
    \item By Proposition \ref{prop:orderbasisiffpt}, both $\map_S$ and $c_u$ are positively triangularly with respect to $\mathcal{B}$, for all $u
    \in F_S$.
    \item Since $K_S$ is a free group, and $M_S=K_S/[K_S,K_S]$, then by Proposition \ref{prop:ptimpliesop}, both $\map$ and $c_u$ preserve a bi-order of $K_S$, for all $u
    \in F_S$.
    \item By Lemma \ref{lem:lex_op}, $\map$ is order-preserving.
\end{enumerate}

The missing ingredients are the $q_\delta$ maps. In the next section we define the $q_\delta$ maps and follow the recipe to prove Theorem \ref{thm:main_thm}.


\section{Proving Theorem \ref{thm:main_thm}}\label{sec:q_map}

\subsection{Defining the \texorpdfstring{$q_{\delta}$}{q} maps} Recall that $\tau$ denotes the permutation of type of $\map$, and,  following Definition \ref{defn:orbits} that $\orb$ is the set of orbits of $\tau$ and $\OS$ (respectively $\cOS$) is the set of orbits of $\tau$ in $S$ (respectively $\cS$).
For each $\delta\in\cOS$, we define $X_{\delta}$ to be $\RR^m$ where $m=|\orb_S|$.
    In this technical section, we define the map $q_{\delta}:\B_{\delta}\to X_{\delta}$ so that $\map$ and $c_u$ induce translations on the image of $\qd$.   
    
    For the entirety this section, view $\delta$ as a fixed orbit in $\cOS$.

\begin{definition}\label{defn:handl}
    For any orbit $\gamma\in\orb$, define $\h_{\gamma}:F_n\to\Z$ by
    \[
        \h_{\gamma}(x_i)=
        \begin{cases}
            1 & i\in\gamma\\
            0 & i\notin\gamma,
        \end{cases}
    \]
     where $x_i$ is a generator of $F_n$. 
\end{definition}
    
Given a word $w$ in $F_n$ expressed in the generators, the map $h_\gamma$ counts the exponents of generators in $w$ whose indices are in $\gamma$. Recall that $f_S:F_n\to F_S$ is the forgetful map from Equation (\ref{eq:def_of_f_S}).

    \begin{lemma}
    \label{lem:hcomp}
        Let $\gamma\in\OS$ and $v,w\in F_n$. Then 
        \begin{enumerate}[label=\textup{(\arabic*)}]
            \item $h_{\gamma}(f_S(w))=h_{\gamma}(w)$, \label{lemcomp1}
            \item $h_{\gamma}(\beta_S(w))=h_{\gamma}(\beta (w))=h_{\gamma}(w).$ \label{lemcomp3}
        \end{enumerate}
        
    \end{lemma}
    \begin{proof}
        Suppose $\gamma\in\OS$ and $v,w\in F_n$.
        
        Proof of \ref{lemcomp1}: Since $\gamma\in\OS$, we have that $h_{\gamma}(x_i)=0$ for all $i\in\comp{S}$ (i.e. $\h_\gamma$ does not count exponents for generators indexed by $\comp{S}$).
        It follows that $h_{\gamma}(f_S(w))=h_{\gamma}(w)$.


        Proof of \ref{lemcomp3}:
        We have that
        \begin{align*}
            h_{\gamma}(\map_S(w))&=h_{\gamma}(f_S(\map(w))) \tag{Definition of $\map_S$}\\
            &=h_{\gamma}(\map(w)). \tag{by \ref{lemcomp1}}
        \end{align*}

        Now note that for each generator $x_i$ of $F_n$, we have that 
        \[
            h_{\gamma}(\map(x_i))=h_{\gamma}(y_ix_{\tau(i)}y_i^{-1})=h_{\gamma}(y_i)+h_{\gamma}(x_{\tau(i)})-h_{\gamma}(y_i)=h_{\gamma}(x_{\tau(i)})
        \]
       where the first equality is by definition of the action of $\map$. Since $i\in\gamma$ if and only if $\tau(i)\in\gamma$, then  $h_{\gamma}(x_{\tau(i)})=h_{\gamma}(x_{i})$  which shows $h_\gamma (\beta(x_i))=\h_\gamma(x_i)$ for each $1\leq i\leq n$.
        It follows that $h_{\gamma}(\map(w))=h_{\gamma}(w)$.
    \end{proof}

\begin{definition}\label{def:vech}
Index the orbits in $\orb_S$ by $\gamma_1,\ldots,\gamma_m$.
Define the epimorphism $\bvec{h}:F_n\to\ZZ^m$ by
\[
    \bvec{h}(w)=(h_{\gamma_1}(w),\ldots,h_{\gamma_m}(w)).\]
\end{definition}
As a vector-valued function, $\bvec{h}$ of a word $w$ keeps track of all of the orbit exponent sums of $w$ in one tuple. With this notation, we can rewrite Lemma \ref{lem:hcomp} as follows.

\begin{prop}
\label{prop:hcomp}
    Let $v,w\in F_n$.
    \begin{enumerate}[label=\textup{(\arabic*)}]
        \item $\bvec{h}(f_S(w))=\bvec{h}(w)$ \label{propcomp1}
        \item $\bvec{h}(\beta_S(w))=\bvec{h}(\beta (w))=\bvec{h}(w)$ \label{propcomp3}
    \end{enumerate}        
\end{prop}


Recall that each generator $x_i$ of $F_n$ has a corresponding $y_i$ determined by the action of $\map$ on $x_i$, $\map(x_i)=y_ix_{\tau(i)}y_i^{-1}$ (from Equation (\ref{eq:braid_action})).

\begin{definition}\label{def:vecg}
Given $i\in\delta$ and a non-negative integer $k$, define
\[
    \bvec{g}(i,k)=\sum_{j=0}^{k-1}\bvec{h}\left(y_{\tau^j(i)}\right)
\]
\end{definition}

The next lemma follows immediately from the definition of $\bvec{g}.$
\begin{lemma}
\label{lemma:g-basic-facts}
    Given $i\in\delta$ and non-negative integers $j, k$ and $l$, we have

\begin{enumerate}[label=\textup{(\arabic*)}]
    \item $\bvec{g}(i,k+l)=\bvec{g}(i,k)+\bvec{g}(\tau^k(i),l)$
    \label{gfact1}
    \item $\bvec{g}(i,1)=\bvec{h}(y_{i})$
    \label{gfact2}
    \item $\bvec{g}(i,0)=\bvec{0}$
    \label{gfact3}
\end{enumerate}

\end{lemma}

\begin{definition}\label{def:vecl}

For each pair of disjoint orbits $\gamma$ and $\gamma'$ in $\orb$, define
    \[
        \l(\gamma,\gamma'):=\sum_{i\in\gamma'}\h_{\gamma}(y_i)
    \]
    Finally, let \[\bvec{\ell}(\delta):=(\ell(\gamma_1,\delta),\ldots,\ell(\gamma_m,\delta))\]
    denote the vector valued version of $\ell$, where $\gamma_1,\ldots,\gamma_m$ are the indexed orbits of $\orb_S$.
\end{definition}

(In Section \ref{sec:thm_with_linking} we prove $\ell$ is the linking number when the orbits correspond to braid components.) 

Let $r=|\delta|$. The following lemma shows that when we compute the sum $\bvec{g}(i,r)$ up to $r$, we are computing the $\bvec{\l}$ map of $\delta$.

\begin{lemma}
\label{lemma:gmodr}
    Let $i\in\delta$ and $r=|\delta|$.
    \begin{equation} \label{eq:gir}
        \bvec{g}(i,r)=\bvec{\ell}(\delta)
    \end{equation}    
\end{lemma}

\begin{proof}
    By Definition \ref{def:vecg},
    \begin{equation*}
        \bvec{g}(i,r)=\sum_{j=0}^{r-1}\bvec{h}(y_{\tau^j(i)}) .
    \end{equation*}
    Since $i\in\delta$, and $|\delta|=r$ we have that $\delta=\{\tau^0(i),\ldots,\tau^{r-1}(i)\}$.
    Thus,
    \[
        \sum_{j=0}^{r-1}\bvec{h}(y_{\tau^j(i)})=\sum_{i\in\delta}\bvec{h}(y_{i})=\bvec{\ell}(\delta) 
    \]
    as desired.
\end{proof}

\begin{definition} \label{def:qd}
    Define $\qd:\B_{\delta}\to X_{\delta}=\RR^m$ as follows
    For each $w\in F_S$ and $i\in\delta$, with $r=|\delta|$, let
    \begin{equation*}
        \qd(w\theta_{i})=\bvec{h}(w)-\bvec{g}(\delta_0,k)+\frac{k\bvec{\ell}(\delta)}{r}        
    \end{equation*}
    where $\delta_0$ is the smallest index in $\delta$ and $k$ is the smallest non-negative integer such that $i=\tau^k(\delta_0)$.
\end{definition}

As we show in Proposition \ref{prop:qdmap} and Proposition \ref{prop:qdcu}, the map $\qd$ is chosen so that the map on $X_{\delta}$ induced by $\map$ is translation by $\frac{\bvec{\ell}(\delta)}{r}$ and for all $u\in F_S$, and the map on $X_{\delta}$ induced by $c_u$ is translation by $\bvec{h}(u)$.

\begin{figure}[h]
    \centering
    \includegraphics[width=0.5\linewidth]{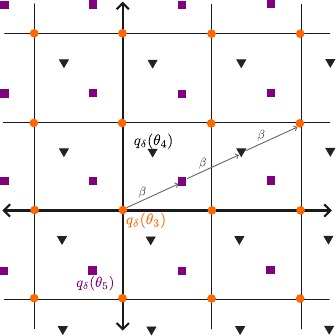}
    \caption{The image of the map $\qd$ from Example \ref{ex:qd}. The orange circles are the elements of $\B_\delta$ of the form $w\theta_3$ and correspond to the integer lattice of $\mathbb{R}^2$, with $\theta_3$ mapped to the origin. The black triangles and purple squares are images of elements of the form $w\theta_4$ and $w\theta_5$ respectively.}
    \label{fig:qd-embedding}
\end{figure}

\begin{example}
    \label{ex:qd}
    We will give an example of the image of $\qd$ for a chosen $\mathcal{B}_\delta$, and action $\beta$. See Figure \ref{fig:qd-embedding}. As in Figure \ref{fig:M_graph}, let $s=2$ and $n=5$. Specifically, suppose $S=\{1,2\}$ and that $\OS=\{\{1\},\{2\}\}$; hence $m=2.$ Then $\overline{S}=\{3,4,5\}$. Further suppose that $\cOS$ contains a single orbit $\delta$ of size three and that the induced action of $\beta$ on $\mathcal{B}_\delta$ is given as follows:
      \begin{align*}
        \theta_3 &\mapsto a_1^2a_2a_1^{-1}\theta_5\\
        \theta_4&\mapsto a_2^{-1}\theta_3\\
        \theta_5&\mapsto a_1a_2\theta_4
    \end{align*}

  \noindent  where the coefficient words in $F_2$ for the images of the $\theta_i$ are $f_S(y_i)$ for each $i\in \overline{S}.$
  
Since $m=2,$ we have that $\qd:\mathcal{B}_\delta\to \mathbb{R}^2$. Definition \ref{def:qd} gives us a formula for the map. First note that $\delta_0=3$ (the smallest index in $\delta).$ Hence, $\qd(w\theta_3)=\bvec{h}(w)$ for any $w\in F_S\cong F_2$ since $k=0$ for these elements. In particular, $\qd(\theta_3)=(0,0)$. In fact $\qd(v\theta_3)=(0,0)$ for any $v\in F_2$ with $\bvec{h}(v)=(0,0)$.



After applying $\beta$ three times to $\theta_3$, by Lemma \ref{lem:braidconjaction} we have that
\[
    \beta^3(\theta_3)=\beta_S^2(a_1^2a_2a_1^{-1})\beta_S(a_1a_2)a_2^{-1}\theta_3,
\]
 and so
\begin{align*}
    \qd(\beta^3(\theta_3))= &\bvec{h}\left(\beta_S^2(a_1^2a_2a_1^{-1})\beta_S(a_1a_2)a_2^{-1}\right)\\
    =&\bvec{h}(a_1^2a_2a_1^{-1})+\bvec{h}(a_1a_2) +\bvec{h}(a_2^{-1})\tag{by Lemma \ref{prop:hcomp} \ref{propcomp3}}\\
    =&(1,1)+(1,1)+(0,-1)=(2,1) \tag{counting exponent sums of $a_1$ and $a_2$}.
\end{align*}
Therefore, since $\beta^3$ acts by the translation vector $(2,1)$, we see that $\beta$ acts by the vector $\left(\frac{2}{3},\frac{1}{3}\right)$ so 
\[
    \qd(\beta(\theta_3))=\qd(a_1^2a_2a_1^{-1}\theta_5)=\left(\frac{2}{3},\frac{1}{3}\right)
\]
and
\[
    \qd(\beta^2(\theta_3))=\qd\left(\beta_S(a_1^2a_2a_1^{-1})a_2^{-1}\theta_4\right)=\left(\frac{4}{3},\frac{2}{3}\right).
\]
See Figure \ref{fig:qd-embedding}. 
\end{example}

\subsection{Properties of \texorpdfstring{$\qd$ }{q}}

Now we will investigate when $\qd$ satisfies \ref{rec1}, \ref{rec2}, and \ref{rec3}. 

\begin{prop}\label{prop:qdmap}
    For all $w\in F_S$ and $i\in\delta$,
     \[
        \qd(\map(w\theta_i))=\qd(w\theta_i)+\dfrac{\bvec{\ell}(\delta)}{r}.
    \]
\end{prop}

\begin{proof}
    
    Let $w\in F_S$, and $i\in\delta$. Recall that $\delta_0$ is the smallest index in $\delta$, and let $k$ be the minimum non-negative integer such that $i=\tau^k(\delta_0)$.
    Note that $0\leq k\leq r-1$.  
    We have that $\tau(i)=\tau^{k+1}(\delta_0)$.
    If $k<r-1$, then $\tau(i)\neq\tau^{\ell}(\delta_0)$ for all $0\leq \ell <k+1$ so $k+1$ is the minimum non-negative power such that $\tau(i)=\tau^j(\delta_0)$.
    We will consider the situation where $k=r-1$ shortly, in which case $\tau(i)=\tau^0(\delta_0)$, but for now we assume $k<r-1$.
    It follows that
     \begin{align*}
        \qd(\beta(w\theta_i))&=\qd\left(\beta_S(w)f_S(y_{i})\theta_{\tau(i)}\right) \hfill \tag{by Lemma \ref{lem:braidconjaction}}\\
        &=\bvec{h}(\beta_S(w)f_S(y_{i}))-\bvec{g}(\delta_0,k+1)+\dfrac{(k+1)\bvec{\ell}(\delta)}{r}  \tag{by definition of $\qd$}\\
        &=\bvec{h}(w)+\bvec{h}(y_{i})-\bvec{g}(\delta_0,k+1)+\dfrac{(k+1)\bvec{\ell}(\delta)}{r}\tag{by Proposition \ref{prop:hcomp} \ref{lemcomp1} \& \ref{lemcomp3}}\\
        &=\bvec{h}(w)+\bvec{h}(y_{i})-\bvec{g}(\delta_0,k)-\bvec{g}(\tau^k(\delta_0),1)+\dfrac{(k+1)\bvec{\ell}(\delta)}{r}\tag{by Lemma \ref{lemma:g-basic-facts} \ref{gfact1}}\\
        &=\bvec{h}(w)+\bvec{h}(y_{i})-\bvec{g}(\delta_0,k)-\bvec{g}(i,1)+\dfrac{(k+1)\bvec{\ell}(\delta)}{r}\tag{by definition of $k$}\\
        &=\bvec{h}(w)+\bvec{h}(y_{i})-\bvec{g}(\delta_0,k)-\bvec{h}(y_{i})+\dfrac{(k+1)\bvec{\ell}(\delta)}{r}\tag{by Lemma \ref{lemma:g-basic-facts} \ref{gfact2}}\\
        &=\bvec{h}(w)-\bvec{g}(\delta_0,k)+\dfrac{k\bvec{\ell}(\delta)}{r}+\dfrac{\bvec{\ell}(\delta)}{r}\\
        &=\qd(w\theta_i)+\dfrac{\bvec{\ell}(\delta)}{r} \tag{by Definition of $\qd$}
    \end{align*}
    as desired.
    Now in the case that $k=r-1$, we have that $i=\tau^k(i)=\tau^{r-1}(i) $ and hence $\tau(i)=\tau^r(\delta_0)=\delta_0$. Now,

    \begin{align*}
        \qd(\beta(w\theta_i))&=\qd\left(\beta_S(w)f_S(y_{i})\theta_{\tau(i)}\right)\\
        &=\qd\left(\beta_S(w)f_S(y_{\tau^{r-1}(\delta_0)})\theta_{\delta_0}\right)\\
        &=\bvec{h}(\beta_S(w)f_S(y_{\tau^{r-1}(\delta_0)}))-\bvec{g}(\delta_0,0)+\dfrac{0\bvec{\ell}(\delta)}{r}\tag{Definition of $\qd$}\\
        &=\bvec{h}(w)+\bvec{h}(y_{\tau^{r-1}(\delta_0)})\tag{by Proposition \ref{prop:hcomp} \ref{lemcomp1} \& \ref{lemcomp3}}\\
        &=\bvec{h}(w)+\bvec{g}(\tau^{r-1}(\delta_0),1) \tag{by Lemma \ref{lemma:g-basic-facts} \ref{gfact2}}\\
        &=\bvec{h}(w)-\bvec{g}(\delta_0,r-1)+\bvec{g}(\delta_0,r)\tag{by Lemma \ref{lemma:g-basic-facts} \ref{gfact1}}\\
          &=\bvec{h}(w)-\bvec{g}(\delta_0,r-1)+\bvec{\ell}(\delta)\tag{by Lemma \ref{lemma:gmodr}}\\
         &=\bvec{h}(w)-\bvec{g}(\delta_0,r-1)+\dfrac{r\bvec{\ell}(\delta)}{r}\\
        &=\bvec{h}(w)-\bvec{g}(\delta_0,r-1)+\dfrac{(r-1)\bvec{\ell}(\delta)}{r}+\dfrac{\bvec{\ell}(\delta)}{r}\\
        &=\qd(w\theta_i)+\dfrac{\bvec{\ell}(\delta)}{r}\tag{Definition of $\qd$}.
    \end{align*}
\end{proof}

\begin{prop}\label{prop:qdcu}
    For all $w\in F_S$ and $i\in\delta$, we have:
    \[
        \qd(c_u(w\theta_i))=\bvec{h}(u)+\qd(w\theta_i) .
    \]
\end{prop}

\begin{proof}
    Let $w,u\in F_S$ and $i\in\delta$ be arbitrary. Recall that $\delta_0$ is the smallest index in $\delta$; let $k$ be the minimum non-negative integer such that $i=\tau^k(\delta_0)$. Then
    \begin{align*}
        \qd(c_u(w\theta_i))&=\qd(uw\theta_{i}) \tag{by Lemma \ref{lem:braidconjaction}}\\
        &=\bvec{h}(uw)-\bvec{g}(\delta_0,k) +\dfrac{k\bvec{\ell}(\delta)}{r} \tag{by Definition  \ref{def:qd}}\\
        &=\bvec{h}(u)+\bvec{h}(w)-\bvec{g}(\delta_0,k) +\dfrac{k\bvec{\ell}(\delta)}{r}\\
        &=\bvec{h}(u)+\qd(w\theta_i) \tag{by Definition \ref{def:qd}}
    \end{align*}

    as desired.
\end{proof}

\begin{lemma}\label{lem:translation}
    The maps $\map$ and $c_u$ induce well-defined maps on the image of $\qd$ and further, these maps are translations.
    In particular, $\qd$ satisfies \ref{rec2} and \ref{rec3}.
\end{lemma}

\begin{proof}
    The induced maps $\beta$ and $c_u$ on $\qd(\mathcal{B}_\delta)$ are defined as $\qd\circ \beta\circ \qd^{-1}$ and $\qd\circ c_u\qd^{-1}$ respectively. First we show these are well-defined actions.
    Let $w,v\in F_S$ and $i,j\in\delta$.  Recall that $\delta_0$ is the smallest index in $\delta$ and let $k_i$ and $k_j$ be the minimal non-negative integers so that $i=\tau^{k_i}(\delta_0)$ and $j=\tau^{k_j}(\delta_0)$.
    If $\qd(w\theta_i)=\qd(v\theta_j)$, then to check that the action of $c_u$ is well-defined we compute:
    \[
        \qd(c_u(w\theta_i))=\bvec{h}(u)+\qd(w\theta_i)=\bvec{h}(u)+\qd(v\theta_j)=\qd(c_u(v\theta_j))
    \]
    by Proposition \ref{prop:qdmap}
    and similarly,
    \[
        \qd(\map(w\theta_i))=\qd(w\theta_i)+\dfrac{\bvec{\ell}(\delta)}{r}=\qd(v\theta_j)+\dfrac{\bvec{\ell}(\delta)}{r}=\qd(\map(v\theta_j))
    \]
    by Proposition \ref{prop:qdcu}.
   Moreover, we see that $c_u$ induces a bijection on the image of $\qd$ which is translation by $\bvec{h}(u)$, and
    $\map$ induces a bijection on the image of $\qd$ which is translation by $\dfrac{\bvec{\ell}(\delta)}{r}$.
    Therefore, $\qd$ satisfies \ref{rec2} and since translations are injective, $\qd$ satisfies \ref{rec3}.
\end{proof}

Recall that $\gamma_i$ for each $1\leq i\leq m$ are the orbits in $\OS$ while $\delta$ is an orbit in $\cOS$.

\begin{prop}\label{prop:gcd-cond-i}
     If $\gcd(\l(\gamma_1,\delta),\ldots,\l(\gamma_m,\delta),r)=1$, then $\qd(w\theta_{i})=\qd(v\theta_{j})$ implies $i=j$.
     In particular, if $\gcd(\l(\gamma_1,\delta),\ldots,\l(\gamma_m,\delta),r)=1$, then $\qd$ satisfies \ref{rec1}.  
\end{prop}

\begin{proof}
    We will show the contrapositive. That is, suppose that $i,j\in\delta$ such that $i\neq j$ and $\qd(w\theta_i)=\qd(v\theta_j)$ for a pair $w\theta_i,v\theta_j\in\B_{\delta}$;
    we will show that $\gcd(\l(\gamma_1,\delta),\ldots,\l(\gamma_m,\delta),r)\neq 1$.

    Let $k_i$ and $k_j$ be the minimal non-negative integers so that $i=\tau^{k_i}(\delta_0)$ and $j=\tau^{k_j}(\delta_0)$.
    If $\qd(w\theta_{i})=\qd(v\theta_{j})$, then by definition $\qd$ we must have

    \[
        \bvec{h}(w)-\bvec{g}(\delta_0,k_i)+\dfrac{k_i\bvec{\ell}(\delta)}{r}=\bvec{h}(v)-\bvec{g}(\delta_0,k_j)+\dfrac{k_j\bvec{\ell}(\delta)}{r}.
    \]

    In particular, since all terms involving $\bvec{h}$ and $\bvec{g}$ are vectors of integers, we must have that 

    \[    
        \dfrac{k_i\bvec{\ell}(\delta)}{r}\equiv \dfrac{k_j\bvec{\ell}(\delta)}{r} \pmod 1
    \]
    recall that 

    \[
        \bvec{\ell}(\delta)=(\ell(\gamma_1,\delta),\ell(\gamma_2,\delta),\ldots, \ell(\gamma_m,\delta))
    \]
    and so $\dfrac{k_i\ell(\gamma_{t},\delta)}{r}\equiv \dfrac{k_j\ell(\gamma_{t},\delta)}{r} \pmod 1$ for each $1\leq t\leq m$ must hold. This is equivalent to 

    \begin{align*}
        {k_i\ell(\gamma_t,\delta)}\equiv {k_j\ell(\gamma_t,\delta)} \pmod r  \\
        \iff (k_i-k_j)\ell(\gamma_t,\delta)\equiv 0 \pmod r.
    \end{align*}

     In other words, $r$ divides $(k_i-k_j)\ell(\gamma_t,\delta)$ for each $1\leq t \leq m$.
     Now, let $r'=\dfrac{r}{\gcd(r, k_i-k_j)}$ so that $\gcd(r',k_i-k_j)=1$.
     Then since $r'$ divides $r$, it also divides $(k_i-k_j)\ell(\gamma_t,\delta)$.
     Therefore, we must have that $\ell(\gamma_t,\delta)=n_tr'$ for some integer $n_t$.

     Finally, since $i\neq j$, we have that $k_i\not\equiv k_j \pmod r$. Thus, we know that $r$ does not divide $k_i-k_j$ so that $r'>1$. To reach our desired conclusion, we note that we have $\ell(\gamma_t,\delta)=n_tr'$ for each $1\leq t \leq m$ so that 

     $$\gcd(\ell(\gamma_1,\delta),\dots,\ell(\gamma_m,\delta),r)\geq\gcd(r',r)=r'\neq 1$$
\end{proof}

    \subsection{Proving Theorem \ref{thm:main_thm}}
    Let $X$ be the disjoint union of all the $X_{\delta}$'s as follows.
    \[
        X=\bigsqcup_{\delta\in \comp{C}}X_{\delta}
    \]
    Choose a total order $<_{*}$ of $\cOS$, and
    choose a translation invariant total order $<_{\RR}$ of $\RR^m$.
    For all $x,y\in X$, let $x<_Xy$ if and only if
    \begin{enumerate}
        \item $x\in X_{\delta}$ and $y\in X_{\delta'}$ and $\delta<_*\delta'$ or
        \item $x,y\in X_{\delta}=\RR^m$ and $x<_{\RR}y$.
    \end{enumerate} 
    Define $q:\B\to X$ by $ q(w\theta_i)=q_{\delta}(w\theta_i)$ when $i\in\delta$.
    
    \begin{lemma} \label{lem:conditionssatisftied}
        If $\gcd(\l(\gamma_1,\delta),\ldots,\l(\gamma_m,\delta),r)=1$ for each $\delta\in\cOS$, then the ordered set $(X,<_X)$ and the map $q$ satisfy conditions \ref{rec1}, \ref{rec2}, \ref{rec3}, and \ref{rec4} of Lemma \ref{lem:general_recipe}.
    \end{lemma}

    \begin{proof}
        For each $\delta\in\cOS$, suppose that $\gcd(\l(\gamma_1,\delta),\ldots,\l(\gamma_m,\delta),r)=1$.
        By Lemma \ref{lem:translation} and Proposition \ref{prop:gcd-cond-i}, each $q_{\delta}$ satisfies \ref{rec1}, \ref{rec2}, and \ref{rec3}.
        The maps $\map$ and $c_u$ induce translations on each $X_{\delta}$ by Lemma \ref{lem:translation}.
        Since $<_{\RR}$ is translation invariant, each $\qd$ satisfies \ref{rec4}.
        Since each $\qd$ satisfies \ref{rec1}, \ref{rec2}, \ref{rec3}, and \ref{rec4}, it follows from Lemma \ref{lem:decomposition} that $q$ satisfies \ref{rec1}, \ref{rec2}, \ref{rec3}, and \ref{rec4}.
    \end{proof}

\begin{thm}[Theorem \ref{thm:main_thm} restated with $\l$ map]
    Let $F_n=\langle x_1,\cdots ,x_n\rangle$, and
    let $\map\in\aut (F_n)$ satisfy 
   $\map(x_i)=y_ix_{\tau(i)}y_i^{-1}$
    for some permutation $\tau\in S_n$. 
    Choose $S$ to be a nonempty union of orbits of $\tau$, and let $\cS$ be $\{1,2,\cdots,n\}-S$.
    Let $\gamma_1,\ldots ,\gamma_m$ be the orbits of $\tau$ contained in $S$. If 
    the following two conditions are true, then $\map$ is order-preserving.

    \begin{enumerate}[label=\textup{(\arabic*)}]
        \item The map $\beta_S$ is an order-preserving automorphism of $F_S$. 
         \item For every orbit $\delta$ of $\tau$ contained in $\cS$,  we have  
        \begin{equation*}              \gcd(\l(\gamma_1,\delta),\ldots,\l(\gamma_m,\delta),r)=1.
        \end{equation*}      
        
    \end{enumerate}

\end{thm}

    \begin{proof}
        Suppose $\map$ satisfies the conditions of the theorem, namely, that $\map_S$ is order-preserving and $\gcd(\l(\gamma_1,\delta),\ldots,\l(\gamma_m,\delta),r)=1$ for each $\delta\in\cOS$.
        By Lemma \ref{lem:conditionssatisftied} and Lemma \ref{lem:general_recipe} there is an order on $\B$ preserved by $\map$ and $c_u$ for all $u\in F_S$.
        Thus, $\map$ and $c_u$ are positively triangular with respect to this ordered basis so by Proposition \ref{prop:ptimpliesop}, there is a bi-order of $K_S$ preserved by $\map$ and $c_u$ for all $u\in F_S$.
        Therefore, $\map$ is order-preserving by Lemma \ref{lem:lex_op}.
    \end{proof}

\section{Applying Theorem \ref{thm:main_thm} to Braids}\label{sec:braids background}

As stated, Theorem \ref{thm:main_thm} applies to any automorphism of the free group satisfying Equation (\ref{eq:braid_action}). 
Considering the braid group $B_n$ as the mapping class group of the disk with  $n$ punctures relative to the disk's boundary, the braid group is a subgroup of the automorphism group of the free group of rank $n$ satisfying Equation (\ref{eq:braid_action}). In this section, we identify and translate the algebraic pieces of Theorem \ref{thm:main_thm} into the language of braids. In particular, we describe $f_S\circ \map|_{F_S}$ as the free group automorphism induced by a subbraid of $\map$. This allows us to reinterpret condition \ref{maincondition_op} of Theorem \ref{thm:main_thm} in terms of subbraids, and further restate the theorem entirely without reference to the forgetful map (see Theorem \ref{thm:main_thm_braid_restated} for the restated version).

The braid group on $n$-strands is generated by the Artin generators $\sigma_1,\dots, \sigma_{n-1}$. There is a surjection from $B_n$ onto the symmetric group on $n$ letters mapping $\sigma_i$ to the transposition swapping $i$ and $i+1$. The image of each braid under this map is called the \emph{permutation type} of the braid.

Let $F_n=\langle x_1,\cdots ,x_n\rangle$ denote the free group of rank $n$ and view $F_n$ as the fundamental group of the $n$-punctured disk, $F_n=\pi_1(D_n)$.
The braid group $B_n$ is the mapping class group of $D_n$, which gives a representation $\phi:B_n\rightarrow \aut(F_n)$ first described by Artin \cite{Art47}.
Explicitly, this representation is given by
\[
    \sigma_i\stackrel{\phi}{\mapsto}\begin{cases}
        x_i\mapsto x_{i+1} \\
        x_{i+1}\mapsto x_{i+1}x_{i}x^{-1}_{i+1} \\
        x_j\mapsto x_j,\quad j\neq i,i+1
    \end{cases}
    \hspace{1.5cm}
    \sigma_i^{-1}\stackrel{\phi}{\mapsto} \begin{cases}
        x_i\mapsto x^{-1}_ix_{i+1}x_i \\
        x_{i+1}\mapsto x_{i} \\
        x_j\mapsto x_j,\quad j\neq i,i+1. \tag{$\dagger$}\label{eq:dagger}
    \end{cases}
\]

We use the convention that the generators of $\pi_1(D_n)$ are oriented counterclockwise around each puncture, see Figure \ref{fig:exterior-disk}.
The representation $\phi$ is injective and we use the standard abusive notation to identify $B_n$ with its image $B_n=\phi(B_n)\subset \aut(F_n)$, and
for $\beta\in B_n$, we write $\beta\in \aut(F_n)$ where $\beta(x):=\phi(\beta)(x)$ is the action of braid $\beta$ on an element $x\in F_n$.

Considering the action on the generators, it is clear that the Artin representation of a braid $\beta$ satisfies Equation (\ref{eq:braid_action})
where $\tau$ is the permutation type of the braid. 
Next we study $f_S\circ \map|_{F_S} $ using the language of subbraids.



\begin{definition}[Subbraid]
    \label{def:subbraid}

Let $\beta$ be a braid in $B_n$ and let $S\subset\{1,\ldots,n\}$ be nonempty.
The \emph{subbraid} $\beta_S\in B_{|S|}$ is the braid obtained by keeping only the strands which start in $S$ (indexed by the bottom of the braid).
Let $\tau$ be the permutation type of $\beta$.
If $\tau(S)=S$, then $S$ is a union of orbits of $\tau$.
In this case, we call the subbraid $\beta_S$ a \emph{natural subbraid}.
Otherwise, we call $\beta_S$ an \emph{unnatural subbraid}. See Figure \ref{fig:subbraid} for examples.

\begin{figure}
    \centering
    \includegraphics[width=0.3\linewidth]{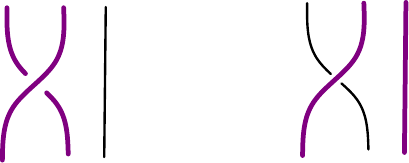}
    \caption{The braid $\sigma_1\in B_3$ with two indicated thickened subbraids. On the left, the subbraid is natural with strands starting and ending in positions 1 and 2. On the right, the subbraid is unnatural with strands starting in positions 1 and 3 and ending in positions 2 and 3.}
    \label{fig:subbraid}
\end{figure}

When $\beta_S$ is a natural subbraid, $\widehat{\beta_S}$ is a sublink of $\widehat{\beta}$.
Unless stated otherwise, all subbraids in this paper should be assumed to be natural.

If $L$ is a sublink of $\widehat{\map}$, let $S_L$ be the union of orbits of $\tau$ so that $\widehat{\beta_{S_L}}=L$. The  \emph{subbraid of $\beta$ corresponding to sublink $L$} is $\beta_{S_L}$ which we denote by $\beta_L$.

Notice if $S=\{1,\ldots,n\}$, or $L=\widehat{\beta}$, the definition allows for a braid to be a subbraid of itself. If $S \neq \{1,\ldots,n\}$ or $L\subsetneq\widehat{\beta}$ then $\beta_S$ or $\beta_L$ is called a \emph{proper subbraid}.

\end{definition}

We now address an abuse of notation regarding the notation $\map_S$. In the previous sections, we denoted $f_S\circ \map|_{F_S} $ by $\map_S$. In Definition \ref{def:subbraid} we define the subbraid $\map_S\in B_{|S|}$. We now also denote the action of the subbraid on $F_S$ by $\map_S$. We prove in the next proposition that these two automorphisms are the same, justifying our abuse of notation. For the remainder of Section \ref{sec:braids background}, we use $\map_S$ to denote only the subbraid and its action, and will explicitly write $f_S\circ \map|_{F_S} $ without calling it $\map_S$.


 \begin{prop}\label{prop:b_s_is_subbraid}
     Let $\beta$ be a braid in $B_n$ with permutation type $\tau$. Let $S$ be a nonempty union of orbits of $\tau$, and let $\beta_S$ be the representation, under $\phi:B_S\rightarrow \aut(F_S)$ in Equation \textup{(}\ref{eq:dagger}\textup{)}, of the subbraid of $\beta$ corresponding to $S$ as defined in Definition \ref{def:subbraid}.

     Let $F_S=\langle x_i \mid i\in S\rangle$ be a free group of rank $|S|$, and
     let $f_S:F_n\to F_S$ be the forgetful map which sends $x_i\mapsto x_i$ if $i\in S$ and $x_i\mapsto 1$ otherwise.
     
     Then, $\beta_S=f_S\circ \map|_{F_S}$ in $\aut(F_S)$.  
     
 \end{prop}   

Before proving Proposition \ref{prop:b_s_is_subbraid}, we define some notation and terminology for clarity.
A subbraid $\beta_S$, possibly unnatural, induces a homeomorphism of a disk with $|S|$ punctures.
Algebraically, there are two ways to view this map which we will denote by $\ovr{\beta_S}$ and $\ovlr{\beta_S}$.
First, the subbraid induces an isomorphism $\ovr{\beta_S}:F_S\to F_{\tau(S)}$ between subgroups of $F_n$.
In this case, the punctures at the bottom of the subbraid are indexed by the numbers in $S$, and the punctures at the top are indexed by the numbers in $\tau(S)$.
Note that $(\beta_S)^{-1}=(\beta^{-1})_{\tau(S)}$ and if another braid $\beta'\in B_n$ has permutation type $\tau'$, then $(\beta\beta')_S=\beta_{\tau'(S)}\beta'_S$ so we have the following equivalences.
\begin{equation} \label{eq:subbraid_ops}
    \ovr{(\beta)_S}^{-1}=\ovr{(\beta^{-1})_{\tau(S)}}\hspace{2cm} \ovr{(\beta\beta')_S}=\ovr{\beta_{\tau'(S)}}\circ\ovr{\beta'_S}
\end{equation}

Now we define the map $\ovlr{\beta_S}:F_S\to F_S$. For this map, both the top and bottom punctures are indexed by the numbers in $S$ (the idea is that we reindex the punctures involving $\beta_S$ on the top so the indices $\tau(i)$ are in $S$ so the codomain of $\ovlr{\beta_S}$ is $F_S$ not $F_{\tau(S)}$).
Identifying the punctured disk on top with the one on the bottom,
we can define an automorphism $\ovlr{\beta_S}:F_S\to F_S$ which can be expressed by the Artin representation as in (\ref{eq:dagger}) as follows.
Denoting the generators of the braid group $B_{|S|}$ by $\omega_i$ for $i=1,\ldots,|S|-1$, we have the following representation $\phi:B_{|S|}\rightarrow \aut(F_{S})$.
\[
    \omega_i\stackrel{\phi}{\mapsto}\begin{cases}
        x_{s_i}\mapsto x_{s_{i+1}} \\
        x_{s_{i+1}}\mapsto x_{s_{i+1}}x_{s_i}x^{-1}_{s_{i+1}} \\
        x_{s_j}\mapsto x_{s_j},\quad j\neq i,i+1
    \end{cases}
    \hspace{0.7cm}
    \omega_i^{-1}\stackrel{\phi}{\mapsto} \begin{cases}
        x_{s_i}\mapsto x^{-1}_{s_i}x_{s_{i+1}}x_{s_i} \\
        x_{s_{i+1}}\mapsto x_{s_i} \\
        x_{s_j}\mapsto x_{s_j},\quad j\neq i,i+1
    \end{cases}
\]
In general, given $\beta$ as a product of $\sigma_i$'s, it is difficult to write $\ovlr{\beta_S}$ as a product of $\omega_i$'s. 

To connect the two different views of the algebraic action of $\beta_S$, we introduce a shifting map which when composed with $\ovlr{\beta_S}$ gives $\ovr{\beta_S}$.
Consider two subsets $S,T\subset\{1,\ldots,n\}$ of size $k$, and order the elements of $S$ and $T$ so that $s_i< s_{i+1}$ and $t_i<t_{i+1}$ for each $i=1,\ldots,k-1$.
Define $\phi_{S,T}:F_S\to F_T$ by $x_{s_i}\mapsto x_{t_i}$ for each $i=1,\ldots,k$.
We have the following relationship between $\ovr{\beta_S}$ and $\ovlr{\beta_S}$.
\begin{equation} \label{eq:ovlr_and_ovr}
    \phi_{S,\tau(S)}\circ\ovlr{\beta_S}=\ovr{\beta_S}
\end{equation}
Notice that if $\tau(S)=S$, then $\phi_{S,\tau(S)}$ is the identity map.
In this case, $\ovlr{\beta_S}$ and $\ovr{\beta_S}$ are the same.

\begin{definition}
We say a braid $\beta\in B_n$ satisfies \emph{property $\star$ for a subset $S\subset\{1,\ldots,n\}$} if the following diagram commutes.
\begin{equation} \tag{$\star$} \label{eq:star}
    \begin{tikzcd}
        F_n \arrow{r}{f_S} \arrow{d}{\beta} & F_S \arrow{d}{\ovr{\beta_S}} \\
        F_n \arrow{r}{f_{\tau(S)}} & F_{\tau(S)}
    \end{tikzcd}
\end{equation}
\end{definition}

\begin{lemma} \label{lem:star_generator}
    Every generator $\sigma_i$ satisfies property \ref{eq:star} for all $S$.
\end{lemma}

\begin{proof}
    Consider an arbitrary generator $\sigma_i\in B_n$. The permutation $\tau$ corresponding to $\sigma_i$ is the transposition $(i\;i+1)$.
    Also, consider an arbitrary $S\subset\{1,\ldots,n\}$ of size $k$, and
    order the elements of $S$ so that $S=\{s_1,\ldots,s_k\}$ with $s_j<s_{j+1}$ for each $j=1,\ldots,k-1$.
    We verify diagram (\ref{eq:star}) commutes in each of the cases when $i$ and $i+1$ are in $S$ or not.

    \underline{Case $i,i+1\in S$:}    
    In this case, $i=s_{\comp{\ell}}$ for some $\comp{\ell}$,
    and $i+1=s_{\comp{\ell}+1}$.
    We have that $\ovlr{(\sigma_i)_S}=\omega_{\comp{\ell}}$,
    and since $\tau(S)=S$, we have that $\ovr{(\sigma_i)_S}=\ovlr{(\sigma_i)_S}$ by Equation (\ref{eq:ovlr_and_ovr}).
    We can describe $\ovr{(\sigma_i)_S}$ by the map
    \[
        \ovr{(\sigma_i)_S}(x_{s_{\ell}})=
        \begin{cases}
            x_{s_{\comp{\ell}+1}} & \ell=\comp{\ell}\\
            x_{s_{\comp{\ell}+1}}x_{s_{\comp{\ell}}}x^{-1}_{s_{\comp{\ell}+1}} & \ell=\comp{\ell}+1\\
            x_{s_{\ell}} & \ell\neq \comp{\ell},\comp{\ell}+1    
        \end{cases} .
    \]
    Consider a basis element $x_j$ in $F_n$.
    When $j=i$, we have
    \[
        (f_{\tau(S)}\circ\sigma_i)(x_i)=x_{i+1}=x_{s_{\comp{\ell}+1}}=\ovr{(\sigma_i)_S}(x_{s_{\comp{\ell}}})=
        \ovr{(\sigma_i)_S}(f_S(x_{s_{\comp{\ell}}})) =(\ovr{(\sigma_i)_S}\circ f_S)(x_{i}).
    \]
    When $j=i+1$, we have
    \[
        (f_{\tau(S)}\circ\sigma_i)(x_{i+1})=x_{i+1}x_{i}x_{i+1}^{-1}=x_{s_{\comp{\ell}+1}}x_{s_{\comp{\ell}}}x_{s_{\comp{\ell}+1}}^{-1}=\ovr{(\sigma_i)_S}(x_{s_{\comp{\ell}+1}})=
        (\ovr{(\sigma_i)_S}\circ f_S)(x_{i+1}).
    \]
    When $j\in S$ and $j\neq i,i+1$, then $j=s_{\ell}$ for some $\ell\neq\comp{\ell},\comp{\ell}+1$ so we have
    \[
        (f_{\tau(S)}\circ\sigma_i)(x_j)=x_j=x_{s_{\ell}}=\ovr{(\sigma_i)_S}(x_{s_{\ell}})=
        (\ovr{(\sigma_i)_S}\circ f_S)(x_{j}).
    \]
    When $j\notin S$, we have
    \[
        (f_{\tau(S)}\circ\sigma_i)(x_j)=f_{\tau(S)}(x_{j})=1=\ovr{(\sigma_i)_S}(1)=
        \ovr{(\sigma_i)_S}(f_S(x_j)) =(\ovr{(\sigma_i)_S}\circ f_S)(x_{j}).
    \]

    \underline{Case $i\in S$ and $i+1\notin S$:}
    In this case, $i=s_{\comp{\ell}}$ for some $\comp{\ell}$.
    The subbraid $(\sigma_i)_S$ is the identity braid so $\ovlr{(\sigma_i)_S}:F_S\to F_S$ is the identity map so $\ovr{(\sigma_i)_S}=\phi_{S,\tau(S)}$ by Equation (\ref{eq:ovlr_and_ovr}).
    The set $\tau(S)$ is as follows.
    \[
        \tau(S)=\{s_1,\ldots,s_{\comp{\ell}-1},s_{\comp{\ell}}+1,s_{\comp{\ell}+1},\ldots,s_k\}
    \]
    so we can describe $\ovr{(\sigma_i)_S}$ by the map
    \[
        \ovr{(\sigma_i)_S}(x_{s_{\ell}})=
        \begin{cases}
            x_{s_{\comp{\ell}}+1} & \ell=\comp{\ell}\\
            x_{s_{\ell}} & \ell\neq \comp{\ell}
        \end{cases}
    \]

    Consider a basis element $x_j$ in $F_n$.
    When $j=i$,
    \[
        (f_{\tau(S)}\circ\sigma_i)(x_i)=f_{\tau(S)}(x_{i+1})=x_{i+1}=x_{s_{\comp{\ell}}+1}=\ovr{(\sigma_i)_S}(x_{s_{\comp{\ell}}})=
        \ovr{(\sigma_i)_S}(f_S(x_{s_{\comp{\ell}}})) =(\ovr{(\sigma_i)_S}\circ f_S)(x_{i}).
    \]
    When $j\in S$ and $j\neq i$, then $j=s_{\ell}$ for some $\ell\neq\comp{\ell}$ so
    \[
        (f_{\tau(S)}\circ\sigma_i)(x_j)=x_j=x_{s_{\ell}}=\ovr{(\sigma_i)_S}(x_{s_{\ell}})=
        \ovr{(\sigma_i)_S}(f_S(x_{s_{\ell}})) =(\ovr{(\sigma_i)_S}\circ f_S)(x_{j}).
    \]
    When $j=i+1$, then $j\in\tau(S)$ but not in $S$ so
    \[
        (f_{\tau(S)}\circ\sigma_i)(x_{i+1})=f_{\tau(S)}(x_{i+1}x_{i}x_{i+1}^{-1})=x_{i+1}x_{i+1}^{-1}=1=\ovr{(\sigma_i)_S}(1)=
        (\ovr{(\sigma_i)_S}\circ f_S)(x_{i+1}).
    \]
    When $j\notin S$ and $j\neq i+1$,
    \[
        (f_{\tau(S)}\circ\sigma_i)(x_j)=f_{\tau(S)}(x_{j})=1=\ovr{(\sigma_i)_S}(1)=
        \ovr{(\sigma_i)_S}(f_S(x_j)) =(\ovr{(\sigma_i)_S}\circ f_S)(x_{j}).
    \]

    \underline{Case $i\notin S$ and $i+1\in S$:}
    In this case, $i=s_{\comp{\ell}}-1$ for some $\comp{\ell}$.
    The subbraid $(\sigma_i)_S$ is the identity braid so $\ovlr{(\sigma_i)_S}:F_S\to F_S$ is the identity map so $\ovr{(\sigma_i)_S}=\phi_{S,\tau(S)}$ by Equation (\ref{eq:ovlr_and_ovr}).
    The set $\tau(S)$ is as follows.
    \[
        \tau(S)=\{s_1,\ldots,s_{\comp{\ell}-1},s_{\comp{\ell}}-1,s_{\comp{\ell}+1},\ldots,s_k\}
    \]
    so we can describe $\ovr{(\sigma_i)_S}$ by the map
    \[
        \ovr{(\sigma_i)_S}(x_{s_{\ell}})=
        \begin{cases}
            x_{s_{\comp{\ell}}-1} & \ell=\comp{\ell}\\
            x_{s_{\ell}} & \ell\neq \comp{\ell}
        \end{cases}
    \]

    Consider a basis element $x_j$ in $F_n$.
    When $j=i+1$,
    \begin{align*}
        (f_{\tau(S)}\circ\sigma_i)(x_{i+1})&=f_{\tau(S)}(x_{i+1}x_{i}x_{i+1}^{-1})=x_{i}=x_{s_{\comp{\ell}}-1}=\ovr{(\sigma_i)_S}(x_{s_{\comp{\ell}}})\\
        &=
        \ovr{(\sigma_i)_S}(f_S(x_{s_{\comp{\ell}}})) =(\ovr{(\sigma_i)_S}\circ f_S)(x_{i+1}).
    \end{align*}
    When $j\in S$ and $j\neq i+1$, then $j=s_{\ell}$ for some $\ell\neq\comp{\ell}$ so
    \[
        (f_{\tau(S)}\circ\sigma_i)(x_j)=x_j=x_{s_{\ell}}=\ovr{(\sigma_i)_S}(x_{s_{\ell}})=
        \ovr{(\sigma_i)_S}(f_S(x_{s_{\ell}})) =(\ovr{(\sigma_i)_S}\circ f_S)(x_{j}).
    \]
    When $j\notin S$,
    \[
        \sigma_i(x_j)=
        \begin{cases}
            x_{i+1} & j=i\\
            x_j & j\neq i    
        \end{cases} .
    \]
    In both cases $(f_{\tau(S)}\circ\sigma_i)(x_j)=1$ so
    \[
        (f_{\tau(S)}\circ\sigma_i)(x_{i})=1=\ovr{(\sigma_i)_S}(1)=
        (\ovr{(\sigma_i)_S}\circ f_S)(x_{i}).
    \]

    \underline{Case $i,i+1\notin S$:}    
    We can describe $\ovr{(\sigma_i)_S}:F_S\to F_S$ by the map $x_{s_{\ell}}\mapsto x_{s_{\ell}}$ for all $\ell=1,\ldots,k$.
    
    Consider a basis element $x_j$ in $F_n$.
    When $j\in S$, then $j=s_{\ell}$ for some $\ell$ so
    \[
        (f_{\tau(S)}\circ\sigma_i)(x_j)=x_j=x_{s_{\ell}}=\ovr{(\sigma_i)_S}(x_{s_{\ell}})=
        \ovr{(\sigma_i)_S}(f_S(x_{s_{\ell}})) =(\ovr{(\sigma_i)_S}\circ f_S)(x_{j}).
    \]
    When $j\notin S$, then
    \[
        \sigma_i(x_j)=
        \begin{cases}
            x_{i+1} & j=i\\
            x_{i+1}x_{i}x^{-1}_{i+1} &j=i+1\\
            x_j & j\neq i,i+1    
        \end{cases} .
    \]
    In all three cases $(f_{\tau(S)}\circ\sigma_i)(x_j)=1$ so
    \[
        (f_{\tau(S)}\circ\sigma_i)(x_j)=1=\ovr{(\sigma_i)_S}(1)=(\ovr{(\sigma_i)_S}\circ f_S)(x_j) .
    \]

    Thus in all cases, $f_{\tau(S)}\circ\sigma_i=\ovr{(\sigma_i)_S}\circ f_S$.
    Therefore, $\sigma_i$ satisfies property \ref{eq:star}.
\end{proof}

\begin{lemma} \label{lem:star_product}
    If an $n$-strand braid $\beta$ satisfies property \ref{eq:star} for all $S$, then so does $\beta^{-1}$.
    If $n$-strand braids $\beta$ and $\beta'$ each satisfies property \ref{eq:star} for all $S$, then so does $\beta\beta'$.
    Consequently, all braids satisfy property \ref{eq:star} for all $S$.
\end{lemma}

\begin{proof}
    Let $\tau$ and $\tau'$ be the permutations of $\beta$ and $\beta'$ respectively.
    Consider $S\subset\{1,\ldots,n\}$, and let $T=\tau^{-1}(S)$.
    Since $\beta$ satisfies property star \ref{eq:star}, the following diagram commutes.
    \begin{center}
        \begin{tikzcd}
            F_n \arrow{r}{f_{T}} \arrow[d, "\beta",leftrightarrow] & F_{T} \arrow[d, "\ovr{\beta_{T}}", leftrightarrow] \\
            F_n \arrow{r}{f_{S}} & F_{S}  
        \end{tikzcd}        
    \end{center}
    By (\ref{eq:subbraid_ops}), we have that $\ovr{\beta_{T}}^{-1}=\ovr{(\beta^{-1})_{S}}$.
    It follows that $\beta^{-1}$ satisfies property \ref{eq:star}.
    
    Since $\beta$ and $\beta'$ satisfy property \ref{eq:star},
    the following diagram commutes.

\begin{center}
    \begin{tikzcd}
        F_n \arrow{r}{f_S} \arrow{d}{\beta'} & F_S \arrow{d}{\ovr{\beta'_S}} \\
        F_n \arrow{r}{f_{\tau'(S)}} \arrow{d}{\beta} & F_{\tau'(S)} \arrow{d}{\ovr{\beta_{\tau'(S)}}}\\
        F_n \arrow{r}{f_{\tau\tau'(S)}} & F_{\tau\tau'(S)}
    \end{tikzcd}
\end{center}
Therefore, $\beta\beta'$ satisfies property \ref{eq:star}.

Since, by Lemma \ref{lem:star_generator}, each generator of the braid group $B_n$ satisfies property \ref{eq:star}, it follows that every braid in $B_n$ satisfies property \ref{eq:star}.
\end{proof}

\begin{proof}[Proof of Proposition \ref{prop:b_s_is_subbraid}]
    Suppose $\beta$  is a braid in $B_n$ with permutation type $\tau$, and suppose $S$ is a nonempty union of orbits of $\tau$ so that $\tau(S)=S$.
    In this case, we have the equality $\ovlr{\beta_S}=\ovr{\beta_S}$ so we refer to both maps as $\beta_S$.

    By Lemma \ref{lem:star_product}, $\beta$ satisfies property \ref{eq:star} for all $S$ so $f_S\circ\beta=\beta_S\circ f_S$.
    Let $\iota_S:F_S\to F_n$ be the inclusion map so that $f_S\circ\iota_S$ is the identity map on $F_S$.
    Then we have that
    \[
        f_S\circ \beta|_{F_S}=f_S\circ\beta\circ\iota_S=\beta_S\circ f_S\circ\iota_S=\beta_S
    \]
    as desired.

\end{proof}

With Proposition \ref{prop:b_s_is_subbraid} completed, we can now restate Theorem \ref{thm:main_thm} for braids.

Let $\map$ a braid in $B_n$ with permutation type $\tau$.
Choose $S$ to be a nonempty union of some of the orbits of $\tau$ and let $\cS$ be $\{1,2,\cdots,n\}-S$ and $\gamma_1,\ldots ,\gamma_m$ be the orbits of $\tau$ contained in $S$. 
Using the language of subbraids, $\map_S$ and $\map_{\cS}$ are natural subbraids of $\map$ corresponding to $S$ and $\cS$, and $\map$ is the union of $\map_S$ and $\map_{\cS}$.
The orbits of of $\tau$ in $S$ correspond to knot components of the closure $\widehat{\map_{S}}$ and the orbits of of $\tau$ in $\cS$ correspond to knot components of the closure $\widehat{\map_{\cS}}$.

\begin{thm}[Theorem \ref{thm:main_thm} restated for braids]\label{thm:main_thm_braid_restated}
Let $\map$ be a braid in $B_n$ with permutation type $\tau$ and suppose $\map$ is the union of two natural subbraids $\beta_L$ and $\beta_J$.
    Let  $\gamma_1,\ldots ,\gamma_m$ be the orbits of $\tau$ corresponding to $\beta_L$ and let $S$ be the union of these orbits. 
    Let $\cS$ be $\{1,2,\cdots,n\}-S$.
    If 
    the following two conditions are true, then $\map$ is order-preserving.

    \begin{enumerate}
        \item $\map_L$ is order-preserving, and
         \item  For every orbit $\delta$ of $\tau$ contained in $\cS$,  we have  
        \[
              \gcd\left(\sum_{i\in\delta}\h_{\gamma_1}(y_i),\ldots,\sum_{i\in\delta}\h_{\gamma_m}(y_i),|
            \delta|\right)=1. 
        \]

    \end{enumerate}

\end{thm}

\begin{proof}
    Since the subbraid $\beta_L$ is order-preserving and $\beta_L=\beta_S=f_S\circ\beta|_{F_S}$ by Proposition \ref{prop:b_s_is_subbraid}, condition \ref{maincondition_op} of Theorem $\ref{thm:main_thm}$ is equivalent to condition \ref{maincondition_op} of this theorem for braid actions.
\end{proof}

\section{Connections to Linking Number and Proof of Theorem \ref{thm:main_thm_with_linking}} \label{sec:thm_with_linking}

In the previous section, we translated the algebraically stated Theorem \ref{thm:main_thm} into the language of braids and subbraids in Theorem \ref{thm:main_thm_braid_restated}. 
The last remaining hurdle to prove Theorem \ref{thm:main_thm_with_linking} is to interpret the $\gcd$ condition in Theorem \ref{thm:main_thm_braid_restated} in terms of the linking number.
\begin{definition}[Linking number]

Let $L$ be an oriented $m$-component link in $S^3$, let $X_L$ be the exterior of $L$, and let $\mu_1,\ldots,\mu_m$ be the meridians of the components of $L$.
The homology group $H_1(L_K;\ZZ)$ is isomorphic to $\ZZ^m$ for which the homology classes of the meridians form a basis.
Consider the map $\nu:H_1(L_K;\ZZ)\to\ZZ$ defined by mapping the class of each $\mu_i$ to 1.
The \emph{linking number} of $L$ and $L'$, denoted $\lk(L,L')$, is the image of the homology class of $L'$ under $\nu$.
\end{definition}

The following fact follows immediately by an elementary homology argument.

\begin{prop} \label{prop:linking}
    Suppose $K$ is a knot in the exterior of a link $L$.
    Denote the components of $L$ by $K_1,\ldots,K_m$.
    Then, the homology class of $K$ is the tuple $(\lk(K_1,K),\ldots,\lk(K_m,K))$.
\end{prop}

In Section \ref{sec:key_lemma}, we prove a series of technical lemmas to arrive at the key Lemma \ref{lem:linkingl} which relates the $\ell$ map (from Definition \ref{defn:handl}) with the linking number. Finally in Section \ref{sec:proof_of_main_with_linking} we prove Theorem \ref{thm:main_thm_with_linking}.

\subsection{Key Lemma}\label{sec:key_lemma}
Let $\beta\in B_n$ with permutation type $\tau$, and let $\orb$ be the orbits of $\tau$.

Recall from Definition \ref{defn:handl} that for any orbit $\gamma\in\orb$, the $h_\gamma$ map is defined $\h_{\gamma}:F_n\to\Z$ by
    \[
        \h_{\gamma}(x_i)=
        \begin{cases}
            1 & i\in\gamma\\
            0 & i\notin\gamma.
        \end{cases}
    \]
    For each pair of disjoint orbits $\gamma$ and $\gamma'$ in $\orb$, the $\ell$ map from in Definition \ref{def:vecl} is
    \[
        \l(\gamma,\gamma'):=\sum_{i\in\gamma'}\h_{\gamma}(y_i).
    \]
In this section we prove a key lemma, Lemma \ref{lem:linkingl}, which relates the $\ell$ map to the linking number.

Choose an orientation of the braided link $\br(\beta)$ by orienting all the strands of $\beta$ upwards and orienting the braid axis $A$ so that it links with the braid strands positively.    
Each orbit $\gamma$ in $\orb$ corresponds to a knot component $K_{\gamma}=\widehat{\beta_{\gamma}}$ in the braided link $\br(\beta)$.
\begin{lemma} \label{lem:linkingl}
    For every orbit $\delta$ in $\orb$, we have that
    \[
        |\delta|=\lk(A,K_{\delta}),
    \]
    and for each disjoint pair of orbits $\gamma$ and $\delta$ in $\orb$, we have that
    \[
        \l(\gamma,\delta)=\lk(K_{\gamma},K_{\delta}) .
    \]
\end{lemma}

\begin{remark}
    Here we've chosen an orientation of $\br(\beta)$.
    However, no matter the orientation of $\br(\beta)$, it is always true that $|\l(\gamma,\delta)|=|\lk(K_{\gamma},K_{\delta})|$ for any pair of disjoint orbits $\gamma$ and $\delta$ in $\orb$.
\end{remark}

\begin{figure}
    \centering
    \includegraphics[width=0.9\linewidth]{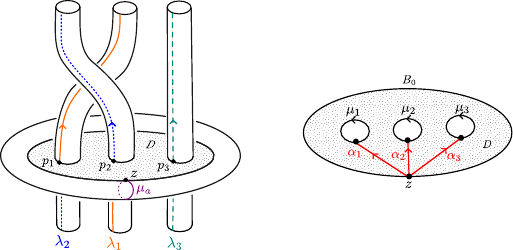}
    \caption{On the left is a diagram of the exterior of the braided link $\widehat{\map}\cup A$. This 3-manifold is fibered over the circle; the dotted surface $D$ is a fiber. Note that $\lambda_1\cup\lambda_2$ together form a single longitude for one of the components of the braided link.  On the right we zoom in on $D$ to indicate a basis for $\pi_1(D)$.}
    \label{fig:exterior-disk}
\end{figure}

Before proving Lemma \ref{lem:linkingl}, we need to establish some notation and prove a series of technical lemmas, Lemmas \ref{lem:monoh}-\ref{lem:homotopy}.
Let $X_{\beta}$ be the exterior of $\br(\beta)$.
The space $X_{\beta}$ is a fiber bundle over $S^1$ where the fiber $D$ is a genus zero surface with $n+1$ boundary components. 
One boundary component $B_0$ is the Seifert longitude of the braid axis, while the remaining $n$ of the boundary components are meridians of the braid strands; see Figure \ref{fig:exterior-disk}.

Choose a base point $z$ on $B_0$.
For each $i=1,\ldots,n$, let $\mu_i$ be a meridional loop, corresponding to the $i$th strand of $\beta$, based at a point $p_i$ and let $\alpha_i$  be an arc from $z$ to $p_i$.
Note that $\pi_1(D)\cong F_n$ where $x_i=\alpha_i\mu_i\alpha_i^{-1}$.
Let $\mu_a$ be a loop in $\partial X_{\beta}$ based at $z$ which is a meridian of the braid axis.

\begin{thm}[\cite{Art47}]\label{thm:artin}
    Let $\eta$ be a loop in the $n$-punctured disk $D$ based at $z$.
    The loop $\mu_a^{-1} \eta\mu_a$ is homotopic to $\beta(\eta)$ in $X_{\beta}$.
\end{thm}

In particular, for each $i$ we have
\begin{equation} \label{eq:braidaction}
    \mu_a^{-1} x_i\mu_a=\beta(x_i)=y_ix_{\tau(i)}y_i^{-1}
\end{equation}
up to homotopy, where the first equality follows from Theorem \ref{thm:artin} and the second from the braid action (Equation (\ref{eq:braid_action})). 

\begin{lemma} \label{lem:monoh}
    Let $w\in F_n$, and $\gamma\in\orb$. Then $h_{\gamma}(\mu_a^{-1} w\mu_a)=h_{\gamma}(w)$.
\end{lemma}

\begin{proof}
    This follows from Lemma \ref{lem:hcomp}\ref{lemcomp3} and Equation (\ref{eq:braidaction}).
\end{proof}

Notice that $x_i$ is homologous in $H_1(D;\ZZ)$ to $\mu_i$ for each $i$,
and the set of homology classes $\{\mu_1,\ldots, \mu_n\}$ is a basis of $H_1(D;\ZZ)$.
Recall that each orbit $\gamma\in\orb$ corresponds to a knot component $K_{\gamma}$ of $\widehat{\beta}$.
Let $\mu_{\gamma}$ be a meridian of $K_{\gamma}$ for each orbit $\gamma$.
The set of homology classes $\{\mu_a\}\cup\{\mu_{\gamma}\}_{\gamma\in\tau}$ is a basis of $H_1(X_{\beta};\ZZ)$.

\begin{lemma} \label{lem:hhomology}
    Let $g\in \pi_1(D)$. Then the homology class of $g$ in $H_1(X_{\beta};\ZZ)$ is $\sum\limits_{\gamma\in\orb}h_{\gamma}(g)\mu_{\gamma}$.
\end{lemma}

\begin{proof}
    The inclusion map $D\hookrightarrow X_{\beta}$ induces a homomorphism $H_1(D;\ZZ)\to H_1(X_{\beta};\ZZ)$ which maps $\mu_i\mapsto\mu_{\gamma}$ where $i\in\gamma$.
    Since $x_i$ is homologous to $\mu_i$, the lemma conclusion follows.
\end{proof}

Let $\lambda_i$ be an arc going upward from $p_i$ to $p_{\tau(i)}$ on $\partial X_{\beta}$ which only intersects $\mu_i$ and $\mu_{\tau(i)}$ at the points $p_i$ and $p_{\tau(i)}$ respectively; see Figure \ref{fig:exterior-disk}.

\begin{lemma}\label{lem:homotopy}
    The loop $\mu_a^{-1}\alpha_i\lambda_i\alpha_{\tau(i)}^{-1}$ is homotopic to $y_ix_{\tau(i)}^t$ for some integer $t$.
\end{lemma}

\begin{proof}
    Recall that $x_i=\alpha_i\mu_i\alpha_i^{-1}$.
    Since $\mu_i$ is homotopic to $\lambda_i\mu_{\tau(i)}\lambda_i^{-1}$, we see that, up to homotopy,
    \begin{align*}
        \mu_a^{-1} x_i \mu_a =& \mu_a^{-1} \alpha_i\mu_i\alpha_i^{-1}\mu_a\\
        = & \mu_a^{-1} \alpha_i \lambda_i \mu_{\tau(i)} \lambda_i^{-1} \alpha_i^{-1} \mu_a\\
        =&\mu_a^{-1} \alpha_i \lambda_i \alpha_{\tau(i)}^{-1} \alpha_{\tau(i)} \mu_{\tau(i)} \alpha_{\tau(i)}^{-1} \alpha_{\tau(i)} \lambda_i^{-1} \alpha_i^{-1} \mu_a\\
        =&\mu_a^{-1} \alpha_i \lambda_i \alpha_{\tau(i)}^{-1} x_{\tau(i)} \alpha_{\tau(i)} \lambda_i^{-1} \alpha_i^{-1} \mu_a .
    \end{align*}
    The loop $\mu_a^{-1} \alpha_i \lambda_i \alpha_{\tau(i)}^{-1}$ is homotopic to some loop in $D$ since its image after projecting onto the base space $S^1$ of the bundle $X_\beta$ is null-homotopic. Thus, there exists $v\in F_n$ so that $v=\mu_a^{-1} \alpha_i \lambda_i \alpha_{\tau(i)}^{-1}$. Thus, the computation above shows that $\mu_a^{-1} x_j \mu_a=vx_{\tau_i}v^{-1}$.
    Since $\mu_a^{-1} x_j \mu_a=y_i x_{\tau(i)} y_j^{-1}$ by Equation (\ref{eq:braidaction}),
    we have that $y_i x_{\tau(i)} y_i^{-1}=v x_{\tau(i)} v^{-1}$ in the free group $F_n$.
    Since $F_n$ is free, $v$ must be $y_i$ up to multiplying some power of $x_{\tau(i)}$.
    Therefore, we have $\mu_a^{-1} \alpha_i \lambda_i \alpha_{\tau(i)}^{-1}$ is homotopic to $y_i x_{\tau(i)}^t$ for some integer $t$.
\end{proof}

\begin{proof}[Proof of Lemma \ref{lem:linkingl}]
    Let $\gamma$ and $\delta$ be distinct orbits in $\orb$.
    Let $r=|\delta|$.
    Recall that $\delta_0$ is the minimum index in $\delta$.
    The concatenation $\lambda=\lambda_{\delta_0} \lambda_{\tau(\delta_0)} \cdots  \lambda_{\tau^{r-1}(\delta_0)}$ is a longitude of $K_{\delta}$.

    Let $\overline{L_{\delta}}$ be the link $\br(\beta)-K_{\delta}$, and let $X_{\overline{L_{\delta}}}$ be the exterior of $\overline{L_{\delta}}$. Since $\lambda$ is a longitude of $K_{\delta}$, the homology classes of $\lambda$ and $K_{\delta}$ in $H_1(X_{\overline{L_{\delta}}};\ZZ)$ are the same. 
    By the definition of linking number, we can express the homology class of 
    $K_{\delta}$ in $H_1(X_{\overline{L_{\delta}}};\ZZ)$ as \begin{equation}\label{eq:K_delta}\lk(A,K_{\delta})\mu_a+\sum_{\substack{\gamma\in\orb \\ \gamma\neq\delta}} \lk(K_{\gamma},K_{\delta})\mu_{\gamma}. \end{equation}
    We turn our attention to $\lambda$ and find a way to represent the homology class of $\lambda$ in $H_1(X_{\overline{L_{\delta}}};\ZZ)$ in terms of the $\ell$ map. To do this we consider the loop  $C_{\delta}:=\mu_a^{-r}\alpha_{\delta_0}\lambda\alpha_{\delta_0}^{-1}$.
    \begin{align*}
        C_{\delta} = & \mu_a^{-r}\alpha_{\delta_0}\lambda\alpha_{\delta_0}^{-1} \\
        = & \mu_a^{-r} \alpha_{\delta_0}\lambda_{\delta_0} \lambda_{\tau(\delta_0)} \cdots  \lambda_{\tau^{r-1}(\delta_0)} \alpha_{\delta_0}^{-1} \\
        = & \prod_{k=1}^{r} \left( \mu_a^{-r+k-1}\alpha_{\tau^{k-1}(\delta_0)}\lambda_{\tau^{k-1}(\delta_0)}\alpha_{\tau^{k}(\delta_0)}^{-1} \mu_a^{r-k}\right) .
    \end{align*}
    By Lemma \ref{lem:homotopy}, there are integers $t_1,\ldots,t_r$ such that
    \[
        C_{\delta} = \prod_{k=1}^{r} \left( \mu_a^{-r+k} y_{\tau^{k-1}(\delta_0)}x_{\tau^{k}(\delta_0)}^{t_k} \mu_a^{r-k} \right) .
    \]
    It follows by projecting the loop to the base $S^1$ of the bundle $X_{\map}$ 
    that $C_{\delta}$ is homotopic to a loop in $D$.

    \textit{Claim: For all $\gamma\in\orb$ with $\gamma\neq\delta$,}
    \begin{equation} \label{eq:cdeltaell}
        h_{\gamma}(C_{\delta}) = \l(\gamma,\delta) .
    \end{equation}

    Suppose $\gamma\in\orb$ with $\gamma\neq\delta$.
    Then,
    \begin{align*}
        h_{\gamma}(C_{\delta})= & h_{\gamma}\left(\prod_{k=1}^{r} \left( \mu_a^{-r+k} y_{\tau^{k-1}(\delta_0)}x_{\tau^{k}(\delta_0)}^{t_k} \mu_a^{r-k} \right)\right) \\
        = & \sum_{k=1}^{r} h_{\gamma}\left( \mu_a^{-r+k} y_{\tau^{k-1}(\delta_0)}x_{\tau^{k}(\delta_0)}^{t_k} \mu_a^{r-k} \right) \\
        = & \sum_{k=1}^{r} h_{\gamma}\left( y_{\tau^{k-1}(\delta_0)}x_{\tau^{k}(\delta_0)}^{t_k}  \right) \tag{Lemma \ref{lem:monoh}}\\
        = & \sum_{k=1}^{r} \left(h_{\gamma}(y_{\tau^{k-1}(\delta_0)})+h_{\gamma}(x_{\tau^{k}(\delta_0)}^{t_k}) \right).
    \end{align*}
    Since $\gamma$ and $\delta$ are distinct, we have that $h_{\gamma}(x_i)=0$ for all $i\in\delta$.
    Thus,
    \[
        h_{\gamma}(C_{\delta})=\sum_{k=1}^{r} h_{\gamma}(y_{\tau^{k-1}(\delta_0)}) = \sum_{k\in \delta} h_{\gamma}(y_k) = \l(\gamma,\delta) .
    \]
    This proves the claim.
    
    By Lemma \ref{lem:hhomology} and Equation (\ref{eq:cdeltaell}), there is some integer $t$ so that the homology class of $C_{\delta}$ in $H_1(X_{\beta};\ZZ)$ is
    \[
        \sum_{\gamma\in\orb} h_\gamma (C_{\delta})\mu_{\gamma}=t\mu_{\delta}+\sum_{\substack{\gamma\in\orb \\ \gamma\neq\delta}}h_{\gamma}(C_{\delta})\mu_{\gamma}= t\mu_{\delta}+\sum_{\substack{\gamma\in\orb \\ \gamma\neq\delta}}\l(\gamma,\delta)\mu_{\gamma}.
    \]
    
    By definition, $C_\delta$ is homologous to $\mu_a^{-r}+\lambda$. Thus we can write the homology class of $\lambda$ as
    \[
        t\mu_{\delta}+r\mu_a + \sum_{\substack{\gamma\in\orb \\ \gamma\neq\delta}} \l(\gamma,\delta)\mu_{\gamma} .
    \]
    Therefore, the homology class of $\lambda$ in $H_1(X_{\overline{L_{\delta}}};\ZZ)$ is
    \begin{equation}\label{eq:lambda}
        r\mu_a + \sum_{\substack{\gamma\in\orb \\ \gamma\neq\delta}} \l(\gamma,\delta)\mu_{\gamma} .
    \end{equation}
    Since $\lambda$ is a longitude of $K_{\delta}$,
    the homology classes of $\lambda$ and $K_{\delta}$ in $H_1(X_{\overline{L_{\delta}}};\ZZ)$ are the same. So setting Equation (\ref{eq:lambda}) equal to Equation (\ref{eq:K_delta}) we get
    \[
        r\mu_a + \sum_{\substack{\gamma\in\orb \\ \gamma\neq\delta}} \l(\gamma,\delta)\mu_{\gamma} = \lk(A,K_{\delta})\mu_a+\sum_{\substack{\gamma\in\orb \\ \gamma\neq\delta}} \lk(K_{\gamma},K_{\delta})\mu_{\gamma} .
    \]
    It follows that $|\delta|=r=\lk(A,K_{\delta})$, and for all $\gamma$ disjoint from $\delta$, we have $\l(\gamma,\delta)=\lk(K_{\gamma},K_{\delta})$.
\end{proof}

\subsection{Proof of Theorem \ref{thm:main_thm_with_linking}}\label{sec:proof_of_main_with_linking}

   Let $\beta$ be a braid with closure $\widehat{\beta}$ and braid axis $A$. 
   Suppose $\widehat{\beta}$ is the union of two sublinks $L$ and $J$ with nonempty subbraid $\beta_L$ corresponding to $L$.
   Enumerate the components of $L$ by $K_1,\ldots,K_m$.

    \begin{prop} \label{prop:thm_restate}
        If $\beta_L$ is order-preserving, and for each knot component $K$ of $J$,
        \[
            \gcd\left(\lk(K_1,K),\lk(K_2,K),\ldots ,\lk(K_m,K),\lk(A,K)\right)=1
        \]
        then $\beta$ is order-preserving.
    \end{prop}

    \begin{proof}
        Let $\tau$ be the permutation type of $\beta$.
        As discussed in Section \ref{sec:braids background}, the $n$-strand braid $\beta$ induces an automorphism of $F_n$ where for each $i=1,\ldots,n$, there is a word $y_i\in F_m$ such that $\beta(x_i)=y_ix_{\tau(i)}y_i^{-1}$ (i.e. $\beta$ satisfies Equation (\ref{eq:braid_action})).

        Since $\beta_L$ is a subbraid of $\beta$, there is a subset $S\subset\{1,\ldots,n\}$ corresponding to the subbraid $\beta_L$ as in Definition \ref{def:subbraid}.
        Since $\widehat{\beta_L}=L$ is a sublink of $\widehat{\beta}$, the set $S$ is a union of orbits of $\tau$.
        
        Since the subbraid $\beta_L$ is order-preserving, condition \ref{maincondition_op} of Theorem $\ref{thm:main_thm_braid_restated}$ is satisfied.
        Each component $K_i$ corresponds to an orbit $\gamma_i$ which is a subset of $S$, and each component $K$ of $J$ corresponds to an orbit $\delta_K$ in $\comp{S}$.
        By Lemma \ref{lem:linkingl}, for each component $K$ of $J$, we have that
        \[
            |\delta_K|=\lk(A,K)
        \]
        and
        \[
            \lk(K_i,K)=\ell(\gamma_i,\delta_K)=\sum_{j\in\delta_K}h_{\gamma_i}(y_j)
        \]
        for all $i=1,\ldots,m$.
        Thus, since by assumption,
        \[
            \gcd\left(\lk(K_1,K),\lk(K_2,K),\ldots ,\lk(K_m,K),\lk(A,K)\right)=1
        \]
        for each component $K$ of $J$,
        condition \ref{maincondition_gcd} of Theorem \ref{thm:main_thm_braid_restated} is satisfied.

        Therefore, it follows from Theorem \ref{thm:main_thm_braid_restated} that $\beta$ is order-preserving.
    \end{proof}

    \begin{prop} \label{prop:linking_equivalence}
        If $K$ is a knot component of $J$, then
        \[
            \gcd\left(\lk(K_1,K),\lk(K_2,K),\ldots ,\lk(K_m,K),\lk(A,K)\right)=1
        \]
        if and only if there are sublinks $L_1,\ldots,L_k$ of $L$ so that
        \[
            \gcd\left(\lk(L_1,K),\lk(L_2,K),\ldots ,\lk(L_k,K),\lk(A,K)\right)=1 .
        \]
    \end{prop}

    \begin{proof}
        Let $K$ be a component of $J$.
        Suppose that
        \[
            \gcd\left(\lk(K_1,K),\lk(K_2,K),\ldots ,\lk(K_m,K),\lk(A,K)\right)= 1 .
        \]
        Then, we can choose the knot components $K_1,\ldots,K_m$ to be the desired sublinks $L_1,\ldots,L_k$.

        Suppose that
        \[
            \gcd\left(\lk(K_1,K),\lk(K_2,K),\ldots ,\lk(K_m,K),\lk(A,K)\right)\neq 1 .
        \]
        Then, there is a prime number $p$ which divides $\lk(K_i,K)$ for every $i=1,\ldots,m$ and divides $\lk(A,K)$.
        Let $L'$ be an arbitrary sublink of $L$. Thus, $L'$ is a combination of some subset of the components $\{K_1,\ldots,K_m\}$.
        Therefore, for any chosen orientation of $L'$, we have that $\lk(L',K)$ is a linear combination of the linking numbers $\lk(K_i,K)$ for $i=1,\ldots,m$.
        Since $p$ divides $\lk(K_i,K)$ for each $i$, $p$ must also divide $\lk(L',L)$.
        Since $L'$ is an arbitrary sublink of $L$, we have that for every choice of sublinks $L_1,\ldots,L_k$, $p$ divides $\lk(L_i,K)$ for all $i=1,\ldots,k$,
        and since $p$ also divides $\lk(A,K)$,
        \[
            \gcd\left(\lk(L_1,K),\lk(L_2,K),\ldots ,\lk(L_k,K),\lk(A,K)\right)\neq 1
        \]
        for every choice of sublinks $L_1,\ldots,L_k$.
    \end{proof}

    \begin{proof}[Proof of Theorem \ref{thm:main_thm_with_linking}]
        The theorem follows immediately from Proposition \ref{prop:thm_restate} and Proposition \ref{prop:linking_equivalence}.
    \end{proof}

\section{Corollaries and Examples}\label{sec:corolaries}

Theorem \ref{thm:main_thm_with_linking} has some extraordinary consequences that allow for easy construction of new order-preserving braids by augmenting already known order-preserving braids.
Theorem \ref{thm:main_thm_with_linking} is stated with the perspective of starting with a braid and decomposing it into subbraids with nice properties. For the techniques described below, we will take a different perspective that we start with an already known order-preserving braid and carefully add strands to it to create a larger and new order-preserving braid.



 Recall the gcd condition from Theorem \ref{thm:main_thm_with_linking}: for each knot component $K$ of $J$, there are sublinks $L_1, L_2,\ldots,  L_k$ of $L$ so that
    \[
        \gcd\left(\lk(L_1, K),\lk(L_2, K),\ldots, \lk(L_k, K),\lk(A, K)\right)=1.
    \]

 A trivial way to satisfy this condition is to force one of the linking numbers to be exactly one. There are two easy ways to do this: force all new subbraids to link once with the starting order-preserving subbraid, or force all new strands to link once with the braid axis.

\begin{cor}\label{cor:linking-once}
    Let $\beta$ be the disjoint union of subbraids $\beta_*,\beta_1,\beta_2,\ldots, \beta_n$. If $\beta_*$ is order-preserving and each component of the closures of the other subbraids link once with the closure of $\beta_*$ then $\beta$ is order-preserving.
\end{cor}
\begin{proof} Let $1\leq i\leq k$ and let $\widehat{\beta_*}$ and $\widehat{\beta_i}$ be the closures of $\beta_*$ and $\beta_i$. Let $A$ be the braid axis $K_{i_1},\ldots, K_{i_m}$ be the knotted components of $\widehat{\beta_i}$. By construction $lk(\widehat{\beta_*}, K_{i_j})=1$ for each $1\leq i_j\leq i_m$. Thus,
\[\gcd( lk(\widehat{\beta_*}, K_{i_j}), lk(A, K_{i_j}))=1\]
\end{proof}

\begin{tech}\label{tech:linking-once}
    Start with any order-preserving braid $\beta_*$. Tensor any number of other braids $\beta_1, \beta_2,\ldots, \beta_n$ on either side of $\beta_*$. Modify the diagram so that each component of $\widehat{\beta_1}, \widehat{\beta_2},\ldots \widehat{\beta_n}$  links exactly once with  $\widehat{\beta_*}$. The resulting braid will be coprime to $\beta_*$ and hence order-preserving.
\end{tech}

\begin{figure}[t]
    \centering
    \includegraphics[width=0.6\linewidth]{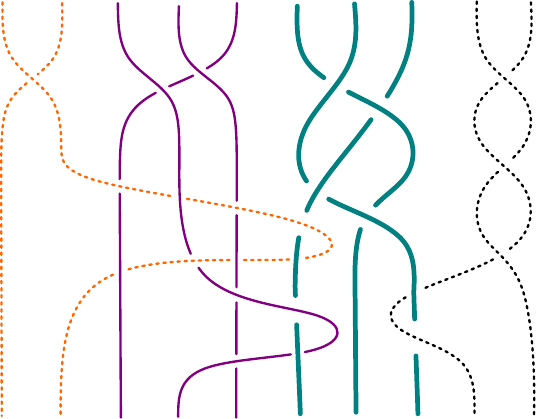}
    \caption{This braid can be seen to be order-preserving by Corollary \ref{cor:linking-once}, see Example \ref{ex:linking-once}. It was designed using Technique \ref{tech:linking-once}, starting with the order-preserving $\beta_*$, the teal (thick) strands. Three other braids $\beta_1:$ orange (dotted, left), $\beta_2:$ purple (center-left) and $\beta_3:$ black (dotted, right) were placed to either side of $\beta_*$. The three added braids were then massaged to link once with the teal strands.}
    \label{fig:linking-once}
\end{figure}

\begin{example}\label{ex:linking-once}
   The braid $\beta$ in Figure \ref{fig:linking-once} is order-preserving. To see this we first point out that $\beta_*$ is order-preserving due to work of Johnson and Khan \cite[Cor 1.9]{JL26}. The other braids $\beta_1,\beta_2$ and $\beta_3$ are \emph{not} order-preserving. However, each of their closures links once with the closure of $\beta_*$. Thus, by Corollary \ref{cor:linking-once}, $\beta$ is order-preserving. Interestingly, $\beta$ has no fixed strands, and \emph{none} of the added braids $\beta_1,\beta_2$ and $\beta_3$ are order-preserving.
\end{example}

Given an order-preserving braid with $n$-strands, adding a pure strand in \emph{any position}  woven into the braid in \emph{any way} results in an $(n+1)$-strand braid which is order-preserving. In fact, weaving in an number of pure strands in any positions into an order-preserving braid will result in an order-preserving braid. This is formally described in the following corollary. The idea is that the new braid will have the original braid as an order-preserving subbraid, and the new strands form a pure subbraid. 
The new enlarged braid is coprime to the original order-preserving braid.

\weaving*


\begin{proof}
 Let $\widehat{\map}=L\cup J$ with $L=\widehat{\map_1}$ and $J=\widehat{\map_2}$. Let $J=J_1\cup J_2\cup\cdots\cup  J_\ell$ be the unknot components of $J$ and let $A$ be the braid axis.
Since $\map_2$ is pure, each of the components $J_i$ links exactly once with $A$, $\lk(A,J_i)=1$. So regardless of the linking between $J_i$ and the components of $L$, 
\[\gcd( lk(L, J_{i}), lk(A, J_{i}))=1\]  and thus $\map$ is coprime to $\map_1$.

\end{proof}

\weavingin*


Notice that neither Theorem \ref{thm:main_thm_with_linking}, Corollary \ref{cor:weavingin}, nor Technique \ref{tech:weavingin} use the fact that pure braids are order-preserving. 

\begin{remark} 
In fact, we can give an entirely independent proof that all pure braids are order-preserving as follows. The unique 1-strand pure braid (the identity braid) is order-preserving. 
Following Technique \ref{tech:weavingin}, any $n$-strand pure braid can be created by starting with a 1-strand pure braid (which is order-preserving) and weaving in $n-1$ pure strands. This $n$-strand pure braid will be coprime to the 1-strand pure subbraid. (In fact, a pure braid is coprime to any of its subbraids!)

Note that a similar argument, but inducting on the number of strands, can be given using techniques of Cai-Clay-Rolfsen \cite{CCR26}.
\end{remark}


The coprime condition satisfies the expected properties for generating order-preserving braids. That is,
if braid $\beta$ is coprime to subbraid $\beta_L$, then 
\begin{itemize}
    \item the mirror of $\beta$ is coprime to the mirror of $\beta_L$,
    \item $\beta^{-1}$ is coprime to $\beta_L^{-1}$, and
    \item $\beta^k$ is coprime to $\beta^k_L$ for any integer $k$.
\end{itemize}
These facts are straightforward to verify since the linking number behaves nicely under mirror image, braid inversion, and braid powers.
Kin-Rolfsen showed that the tensor of two order-preserving braids is order-preserving \cite{KR-BraidsOrderings}. 
Theorem \ref{thm:main_thm_with_linking} can't recover this result in full, but coprimality can say something about tensors. That is, if $\map_1$ is coprime to sub-braid $\map_K$, and $\map_2$ is order-preserving, then $\beta_1 \otimes \beta_2$ is coprime to the sub-braid $\map_K\otimes \map_2$.
Further, if $\map_2$ is coprime to sub-braid $\map_J$, then $\beta_1 \otimes \beta_2$ is coprime to $\beta_K\otimes\beta_J$.



\printbibliography

@article{Art47,
 ISSN = {0003486X, 19398980},
 URL = {http://www.jstor.org/stable/1969218},
 author = {E. Artin},
 journal = {Annals of Mathematics},
 number = {1},
 pages = {101--126},
 publisher = {[Annals of Mathematics, Trustees of Princeton University on Behalf of the Annals of Mathematics, Mathematics Department, Princeton University]},
 title = {Theory of Braids},
 volume = {48},
 year = {1947}
}

@article{JL26,
title = {Order-preserving outer automorphisms of free and surface groups},
journal = {Journal of Algebra},
volume = {701},
pages = {890-928},
year = {2026},
issn = {0021-8693},
doi = {https://doi.org/10.1016/j.jalgebra.2026.03.036},
url = {https://www.sciencedirect.com/science/article/pii/S0021869326002139},
author = {Jonathan Johnson and Khanh Le}
}

@article{CCR26,
      title={Ordered bases, order-preserving automorphisms and bi-orderable link groups}, 
      author={Tommy Wuxing Cai and Adam Clay and Dale Rolfsen},
      volume={180},
      DOI={10.1017/S0305004125101734}, number={1},
      journal={Mathematical Proceedings of the Cambridge Philosophical Society},
      year={2026},
      pages={219–235}
}

@article {CR12,
    AUTHOR = {Clay, Adam and Rolfsen, Dale},
     TITLE = {Ordered groups, eigenvalues, knots, surgery and {$L$}-spaces},
   JOURNAL = {Math. Proc. Cambridge Philos. Soc.},
  FJOURNAL = {Mathematical Proceedings of the Cambridge Philosophical
              Society},
    VOLUME = {152},
      YEAR = {2012},
    NUMBER = {1},
     PAGES = {115--129},
      ISSN = {0305-0041,1469-8064},
   MRCLASS = {57M27 (20F60 57M05 57R58)},
  MRNUMBER = {2860419},
MRREVIEWER = {Peter\ A.\ Linnell},
       DOI = {10.1017/S0305004111000557},
       URL = {https://doi.org/10.1017/S0305004111000557},
}

@article{JJ2,
    title={Residual torsion-free nilpotence, bi-orderability, and two-bridge links},
    DOI={10.4153/S0008414X2300007X},
    journal={Canadian Journal of Mathematics},
    publisher={Canadian Mathematical Society},
    author={Johnson, Jonathan},
    year={2023},
    pages={1–64}
}

@article {JJ1,
      title={Residual torsion-free nilpotence, biorderability and pretzel knots}, 
      author={Jonathan Johnson},
      ljournal={Algebraic and Geometric Topology},
      journal={Algebr. Geom. Topol.},
      year={2023},
      volume={23},
      number={4},
      pages = {1787-1830}

}

@article{JST26,
author = {Johnson, Jonathan and Scherich, Nancy and Turner, Hannah},
title = {Searching for non-order-preserving braids algorithmically},
journal = {International Journal of Algebra and Computation},
pages = {1-18},
year = {2026},
doi = {10.1142/S0218196726500372},

URL = { 
    
        https://doi.org/10.1142/S0218196726500372
    
    

},
eprint = { 
    
        https://doi.org/10.1142/S0218196726500372
    
    

}
}

@article {KR-BraidsOrderings,
    AUTHOR = {Kin, Eiko and Rolfsen, Dale},
     TITLE = {Braids, orderings, and minimal volume cusped hyperbolic
              3-manifolds},
   JOURNAL = {Groups Geom. Dyn.},
  FJOURNAL = {Groups, Geometry, and Dynamics},
    VOLUME = {12},
      YEAR = {2018},
    NUMBER = {3},
     PAGES = {961--1004},
      ISSN = {1661-7207},
   MRCLASS = {57M07 (20F60 57M27)},
  MRNUMBER = {3845714},
MRREVIEWER = {Thomas Koberda},
       DOI = {10.4171/GGD/460},
       URL = {https://doi.org/10.4171/GGD/460},
}

@article{BRW05,
     author = {Steven Boyer and Dale Rolfsen and Bert Wiest},
     title = {Orderable 3-manifold groups},
     journal = {Annales de l'Institut Fourier},
     publisher = {Association des Annales de l'institut Fourier},
     volume = {55},
     number = {1},
     year = {2005},
     pages = {243-288},
     doi = {10.5802/aif.2098},
     zbl = {1068.57001},
     mrnumber = {2141698},
     language = {en},
     url = {http://www.numdam.org/item/AIF_2005__55_1_243_0}
}

@article{JohnSeg26,
  author  = {Jonathan Johnson and Henry Segerman},
  title   = {Non-standard bi-orders on punctured torus bundles},
  journal = {New York Journal of Mathematics},
  volume  = {32},
  year    = {2026},
  pages   = {1064--1088},
  url      = {https://nyjm.albany.edu/j/2026/32-42v.pdf},
  note     = {Published June 21, 2026}
}

@article{Ito17,
  title = {Alexander polynomial obstruction of bi-orderability for rationally homologically fibered knot groups},
  author = {Tetsuya Ito},
  year = {2017},
  journal = {New York J. Math.},
  pages = {497--503},
  volume = {23},
}

@article{CDN16,
  title={Testing Bi-orderability of Knot Groups},
  volume={59},
  DOI={10.4153/CMB-2016-023-6},
  number={3},
  journal={Canadian Mathematical Bulletin},
  publisher={Cambridge University Press},
  author={Adam Clay and Colin Desmarais and Patrick Naylor},
  year={2016},
  pages={472–482}
}

@article{Yam17,
  author = {Takafumi Yamada},
  title = {A family of bi-orderable non-fibered 2-bridge knot groups},
  journal = {Journal of Knot Theory and Its Ramifications},
  volume = {26},
  number = {04},
  pages = {1750011},
  year = {2017},
  doi = {10.1142/S0218216517500110},
  URL = {https://doi.org/10.1142/S0218216517500110}
}

@article{PerRolf03,
  title={On orderability of fibred knot groups},
  volume={135},
  DOI={10.1017/S0305004103006674},
  number={1},
  journal={Mathematical Proceedings of the Cambridge Philosophical Society},
  publisher={Cambridge University Press},
  author={Bernard Perron and Dale Rolfsen},
  year={2003},
  pages={147–153}
}

@article{Mag35,
  author = {W. Magnus},
  journal = {Mathematische Annalen},
  pages = {259-280},
  title = {Beziehungen zwischen Gruppen und Idealen in einem speziellen Ring},
  url = {http://eudml.org/doc/159772},
  volume = {111},
  year = {1935},
}

@article{CGW15,
  title={Residual nilpotence and ordering in one-relator groups and knot groups},
  volume={158},
  DOI={10.1017/S0305004114000644},
  number={2},
  journal={Mathematical Proceedings of the Cambridge Philosophical Society},
  publisher={Cambridge University Press},
  author={I. M. Chiswell and A. M. W. Glass and John S. Wilson},
  year={2015},
  pages={275–288}
}

@article{LRR08,
 title = "Invariant group orderings and Galois conjugates",
 journal = "Journal of Algebra",
 volume = "319",
 number = "12",
 pages = "4891 - 4898",
 year = "2008",
 issn = "0021-8693",
 doi = "https://doi.org/10.1016/j.jalgebra.2008.03.002",
 url = "http://www.sciencedirect.com/science/article/pii/S0021869308001348",
 author = "Peter A. Linnell and Akbar H. Rhemtulla and Dale P.O. Rolfsen"
}

@article{Niel21,
 ISSN = {09093540, 2446077X},
 URL = {http://www.jstor.org/stable/24529483},
 author = {J. Nielsen},
 journal = {Matematisk Tidsskrift. B},
 pages = {77--94},
 publisher = {Mathematica Scandinavica},
 title = {Om Regning med ikke-kommutative Faktorer og dens Anvendelse i Gruppeteorien},
 urldate = {2026-11-12},
 year = {1921}
}

@article{Schr27,
  author = {Schreier, Otto},
  title = {Die Untergruppen der freien Gruppen},
  journal = {Abhandlungen aus dem Mathematischen Seminar der Universit{\"a}t Hamburg},
  year = {1927},
  volume = {5},
  number = {1},
  pages = {161--183},
  issn = {1865-8784},
  doi = {10.1007/BF02952517},
  url = {https://doi.org/10.1007/BF02952517}
}
\end{document}